\documentclass[11pt,a4paper]{article}

\usepackage[T1]{fontenc}
\usepackage[utf8]{inputenc}
\usepackage{lmodern}
\usepackage{microtype}
\usepackage[a4paper,margin=24mm]{geometry}
\usepackage{amsmath,amssymb,amsthm,mathtools}
\usepackage{booktabs}
\usepackage{tabularx}
\usepackage{xcolor}
\usepackage{graphicx,tikz}
\usepackage{hyperref}
\usepackage{hyperxmp}

\definecolor{accent}{RGB}{24,72,128}
\hypersetup{
  keeppdfinfo,
  colorlinks=true,
  linkcolor=accent,
  citecolor=accent,
  urlcolor=accent,
  pdftitle={Target Ramsey Numbers: Smallest Counterexamples, Two-Row Ladders, and Prescribed Profiles},
  pdfauthor={Naoki Yoshida},
  pdfcontacturl={https://orcid.org/0009-0004-1743-1701}
}

\newtheorem{theorem}{Theorem}[section]
\newtheorem{proposition}[theorem]{Proposition}
\newtheorem{lemma}[theorem]{Lemma}
\newtheorem{corollary}[theorem]{Corollary}
\theoremstyle{definition}
\newtheorem{definition}[theorem]{Definition}
\theoremstyle{remark}
\newtheorem{remark}[theorem]{Remark}

\DeclareMathOperator{\TR}{TR}
\DeclareMathOperator{\R}{R}
\newcommand{\boxprod}{\mathbin{\square}}
\newcommand{\E}{\mathbb{E}}
\newcommand{\prob}{\mathbb{P}}

\title{\textbf{Target Ramsey Numbers: Smallest Counterexamples, Two-Row Ladders, and Prescribed Profiles}}
\author{%
  Naoki Yoshida\\
  \normalsize Kyushu Institute of Technology%
}
\date{December 12, 2026 --- Version 5.0.0}

\begin{document}
\maketitle

\begin{abstract}
How many vertices force a monochromatic copy of a graph $G$ together with edge-disjoint monochromatic copies of all the links in a chain leading to it? The bowtie is the smallest graph, by both order and size, for which this requirement costs an extra vertex. Its ordinary and target Ramsey numbers are $9$ and $10$. Among square grids the first gap occurs at $3\times3$, where the ordinary number is $12$ and the target number is at least $14$. For a two-row ladder with $t$ columns we determine the target Ramsey number to first order as $(\sqrt{10}+o(1))t$. The lower bound counts the edges available to bounded-degree links. The upper bound packs ladder blocks using a fractional allocation and a finite interval calculation.

Prescribing the shapes of the links introduces a second threshold. For a fixed graph $F$ and a matching of $q$ additional edges, the least prescribed threshold eventually equals the ordinary Ramsey number $3q+v(F)+\tau(F)-1$. The largest prescribed threshold is $(\max\{3,\sqrt{\chi(F)-1}\}+o(1))q$. Even if every link is connected, the ratio of two thresholds for the same target can be arbitrarily large.


\end{abstract}

\section{Introduction}
\label{sec:intro}

All graphs in this paper are finite, simple, and undirected. For a graph $G$, we write $v(G) = |V(G)|$, $e(G) = |E(G)|$, $\Delta(G)$, $\tau(G)$, and $\chi(G)$ for its order, size, maximum degree, vertex cover number, and chromatic number, respectively. We write $P_k$ for the path on $k$ vertices, $M_q = qK_2$ for a matching of $q$ edges, and $G \boxprod H$ for the Cartesian product. A graph is \emph{isolate-free} if it has no vertex of degree~$0$; every target graph is assumed to be isolate-free with at least one edge. Throughout, a \emph{red--blue colouring} of $K_n$ is a $2$-colouring of $E(K_n)$, and $\R(G)$ denotes the ordinary diagonal Ramsey number of $G$, the least integer $n$ such that every red--blue colouring of $K_n$ contains a monochromatic copy of~$G$.

In ordinary Ramsey theory one asks for a single monochromatic copy of a target graph~$G$. Chartrand and Zhang~\cite{ChartrandZhang2026BICA,ChartrandZhang2026JCMCC} introduced a stronger edge-packing variant in which $G$ must be built up one edge at a time through pairwise edge-disjoint monochromatic subgraphs.

\begin{definition}[Ramsey chain, target Ramsey number, and prescribed profiles]
\label{def:chain}
Let $G$ be an isolate-free graph with $m = e(G) \ge 1$ edges.
\begin{enumerate}
  \item A \emph{Ramsey chain with target $G$} in a red--blue coloured complete graph $K_n$ is a sequence $G_1, G_2, \dots, G_m$ of pairwise edge-disjoint, isolate-free, monochromatic subgraphs of $K_n$ such that
  \[
    e(G_i) = i \quad (1 \le i \le m), \qquad G_i \hookrightarrow G_{i+1} \quad (1 \le i < m), \qquad G_m \cong G,
  \]
  where $G_i \hookrightarrow G_{i+1}$ denotes an ordinary (not necessarily induced) subgraph embedding. The subgraphs $G_1,\dots,G_m$ are called the \emph{links} of the chain. Distinct links may share vertices and may have the same or opposite colours.
  \item The \emph{target Ramsey number} $\TR(G)$ is the least positive integer $n$ such that every red--blue colouring of $K_n$ contains a Ramsey chain with target~$G$.
  \item An \emph{ascending profile} $P = (H_1,\dots,H_m)$ ending in $G$ (written $P \to G$) is a sequence of isomorphism types of isolate-free graphs with $e(H_i)=i$, $H_i \hookrightarrow H_{i+1}$, and $H_m \cong G$. Equivalently, composing the successive embeddings into $H_m$ identifies every profile with an edge ordering of $G$ (taking its $i$-edge prefixes with isolated vertices suppressed). The \emph{prescribed-profile threshold} $\TR(P)$ is the least $n$ such that every red--blue colouring of $K_n$ contains a Ramsey chain $G_1,\dots,G_m$ with $G_i \cong H_i$ for every~$i$.
\end{enumerate}
\end{definition}

Intuitively, $\TR(G)$ is an \emph{adaptive} parameter: the adversary commits to a colouring of $K_n$ first, and we may then choose whichever ascending sequence of subgraphs of $G$ fits best into that colouring. By contrast, $\TR(P)$ is \emph{non-adaptive}: we must commit to the sequence of link shapes $H_1,\dots,H_m$ before seeing the colouring. Every target $G$ and every profile $P \to G$ therefore satisfy the hierarchy
\begin{equation}
\label{eq:basic-chain}
  \R(G) \le \TR(G) \le \min_{P \to G} \TR(P) \le \TR(P) \le \max_{P' \to G} \TR(P'),
\end{equation}
together with the elementary \emph{edge-counting bound} $\TR(G) \ge e(G)+1$, since the links use $1 + 2 + \dots + m = \binom{m+1}{2}$ distinct edges~\cite{ChartrandZhang2026JCMCC}.

Because distinct links are allowed to share vertices and switch colours freely, one might expect that once $K_n$ is large enough to force a monochromatic copy of $G$, the remaining edges easily accommodate the smaller links $G_1,\dots,G_{m-1}$. Indeed, Chartrand and Zhang found $\TR(G) = \R(G)$ for every small graph they examined, and asked whether any isolate-free graph $G$ satisfies $\TR(G) > \R(G)$~\cite{ChartrandZhang2026BICA,ChartrandZhang2026JCMCC}.

Lecomte~\cite{Lecomte2026} answered this question affirmatively. For the square grid $\Gamma_t = P_t \boxprod P_t$, the edge-counting bound gives $\TR(\Gamma_t) \ge 2t(t-1)+1$, whereas Mota, S\'ark\"ozy, Schacht, and Taraz~\cite{MotaSarkozySchachtTaraz2015} proved $\R(\Gamma_t) = (3/2 + o(1))t^2$; hence $\TR(\Gamma_t) > \R(\Gamma_t)$ for all sufficiently large~$t$ (with limiting ratio at least $4/3$). Lecomte also exhibited a second, disconnected family of counterexamples formed by disjoint copies of a fixed graph. Because both arguments are asymptotic, he left open two finite minimality questions~\cite[Remarks~5 and~14]{Lecomte2026}: determining the smallest counterexample by order or by size, and determining the smallest $t$ for which $\TR(\Gamma_t) > \R(\Gamma_t)$.

In this paper we resolve both questions and then develop a broader picture of \emph{why} target Ramsey gaps arise, \emph{when} simple degree obstructions are sharp, and \emph{how dramatically} the choice of prescribed profile can alter the threshold.

\subsection*{Smallest counterexamples}

Why can $\TR(G)$ exceed $\R(G)$ even for a very small graph? Consider the \emph{bowtie} $B$ (also called the $2$-fan $F_2$), consisting of two triangles sharing a single vertex (Figure~\ref{fig:targets}(a)). Its key structural property is robustness under deleting a single edge: both $B$ and every $5$-edge subgraph of $B$ are connected, have $5$ vertices, and contain a triangle. In the colouring of $K_9$ formed by a blue $K_5 \sqcup K_4$ with all crossing edges red ($K_{5,4}$, which is triangle-free), \emph{both} $G_6$ and $G_5$ are forced into the blue $K_5$, whose $10$ edges cannot accommodate the $6+5=11$ edges they require. Our first theorem shows that this $5$-vertex, $6$-edge obstruction is the exact onset of the phenomenon.

\begin{theorem}[Smallest counterexample]
\label{thm:bowtie}
For the bowtie $B$, we have $\R(B) = 9$ and $\TR(B) = 10$. Moreover:
\begin{enumerate}
  \item Every isolate-free graph $G$ with $v(G) \le 4$ or $e(G) \le 5$ (whether connected or disconnected) satisfies $\TR(G) = \R(G)$.
  \item Among isolate-free graphs with $v(G) = 5$ and $e(G) = 6$, the bowtie $B$ is the unique graph satisfying $\TR(G) > \R(G)$, up to isomorphism.
\end{enumerate}
\end{theorem}

Thus $B$ simultaneously attains the minimum order ($5$) and minimum size ($6$) among all counterexamples to $\TR(G) = \R(G)$. Part~(2) leaves open whether there exist six-edge counterexamples on more than five vertices. For square grids, the gap appears immediately after $\Gamma_2 \cong C_4$.

\begin{theorem}[First square grid]
\label{thm:grid}
Let $\Gamma_t = P_t \boxprod P_t$ for $t \ge 2$. The least integer $t \ge 2$ with $\TR(\Gamma_t) > \R(\Gamma_t)$ is $t = 3$. Specifically,
\[
  \R(\Gamma_2) = \TR(\Gamma_2) = 6, \qquad \R(\Gamma_3) = 12, \qquad \text{and} \qquad \TR(\Gamma_3) \ge 14.
\]
\end{theorem}

The exact value of $\TR(\Gamma_3)$ remains open.

\subsection*{A bounded-degree obstruction and its sharpness for ladders}

The proof of $\TR(\Gamma_3) \ge 14$ reveals a second, general mechanism for creating a gap whenever $\Delta(G)$ is bounded. On $K_{13}$, colouring a single star $K_{1,12}$ red and the remaining $K_{12}$ blue already defeats $\Gamma_3$: every red link must be a star of size at most $\Delta(\Gamma_3) = 4$, so the red links can absorb at most $1+2+3+4 = 10$ edges instead of all $12$ red edges, leaving too many edges for the blue $K_{12}$. Replacing the single star centre by a red-incident vertex set $U$ of size~$r$ and optimising~$r$ yields a general lower bound whose leading coefficient in $m$ is $\sqrt{1+D^{-2}}$ for fixed $D$.

\begin{theorem}[Bounded-degree lower bound]
\label{thm:degree}
Let $G$ be an isolate-free graph with $m = e(G) \ge 1$ edges and maximum degree $\Delta(G) \le D$, where $D \ge 1$ is an integer. Then
\begin{equation}
\label{eq:deg-bound}
  D^2 \TR(G)^2 \ge (D^2 + 1)m(m+1).
\end{equation}
The sharpest bound from~\eqref{eq:deg-bound} is obtained at $D = \Delta(G)$.
\end{theorem}

\begin{corollary}
\label{cor:ladders-grids}
\begin{enumerate}
  \item For the two-row ladder $L_t = P_2 \boxprod P_t$, we have
  \[
    \liminf_{t \to \infty} \frac{\TR(L_t)}{\R(L_t)} \ge \frac{\sqrt{10}}{3} > 1,
  \]
  so $\TR(L_t) > \R(L_t)$ for every sufficiently large~$t$.
  \item For the square grid $\Gamma_t = P_t \boxprod P_t$, we have $\liminf_{t \to \infty} \TR(\Gamma_t)/\R(\Gamma_t) \ge \sqrt{17}/3$, improving the bound $4/3$ of~\cite[Corollary~4]{Lecomte2026}. More generally, for the $d$-dimensional grid $\Gamma_{d,t} = P_t^{\boxprod d}$ with fixed $d \ge 2$, $\liminf_{t \to \infty} \TR(\Gamma_{d,t})/\R(\Gamma_{d,t}) \ge \sqrt{4d^2+1}/3$.
\end{enumerate}
\end{corollary}

For two-row ladders $L_t$ ($m=3t-2$, $\Delta=3$), the naive edge-counting bound $\TR(L_t) \ge 3t-1$ fails to separate $\TR(L_t)$ from $\R(L_t) = (3+o(1))t$, whereas Theorem~\ref{thm:degree} supplies the strict margin $\sqrt{10}/3$. this elementary cut colouring turns out to be asymptotically optimal for~$L_t$.

\begin{theorem}[Sharp asymptotic value for two-row ladders]
\label{thm:ladder}
For $L_t = P_2 \boxprod P_t$, we have
\[
  \lim_{t\to\infty}\frac{\TR(L_t)}{t} = \sqrt{10},
  \qquad
  \lim_{t\to\infty}\frac{\TR(L_t)}{\R(L_t)} = \frac{\sqrt{10}}{3}.
\]
\end{theorem}
The first limit shows that the bounded-degree obstruction is asymptotically sharp for two-row ladders; the second follows immediately from $\R(L_t) = (3+o(1))t$~\cite[Corollary~1.4]{MotaSarkozySchachtTaraz2015}.

\subsection*{Fragility of the adaptive gap and sensitivity to prescribed profiles}

Lecomte~\cite[Definition~12 and Remark~13]{Lecomte2026} formulated the prescribed threshold and compared it with the adaptive threshold. For a fixed profile $P=(H_1,\dots,H_m)$ with $m\ge2$, $\TR(P)$ is also the strong Ramsey number of the set $\{H_1,\dots,H_m\}$ in the sense of Chartrand and Zhang~\cite{ChartrandZhangStrongSets}. The links have distinct sizes, so a packing of this set gives a realisation of $P$ by indexing the copies by size. Their computations concern small sets of graphs. Here we vary the profile while holding the final graph fixed and determine the extremal thresholds for a growing family.

Lecomte~\cite[Theorems~6 and~9]{Lecomte2026} showed that $\TR(G)/\R(G)$ is unbounded on connected graphs and that repeated copies of a suitable fixed graph give disconnected counterexamples. For linear forests, the ordinary Ramsey number of the matching extension is already given by the formula of Burr and Roberts~\cite{BurrRoberts1974}. Our matching extensions grow only in their matching component. Our connected construction compares two prescribed thresholds for the same target, with connectivity required of every link.

Having established both finite and asymptotic counterexamples, we turn to two structural questions motivated by Chartrand and Zhang~\cite[Question~4.1]{ChartrandZhang2026JCMCC}: how robust is a gap like $\R(B) < \TR(B)$ under simple perturbations, and how much can $\TR(P)$ vary across different prescribed profiles $P \to G$?

To test both questions cleanly, fix any isolate-free graph $F$ (the \emph{core}) with $h = v(F)$, $e = e(F)$, $\tau = \tau(F)$, and $\chi = \chi(F)$, and extend it by a disjoint matching $M_q = qK_2$ to form $G_q = F \sqcup M_q$. A sharp dichotomy emerges depending on whether the matching or the core is built first.

\begin{theorem}[Collapse of the minimum threshold for matching extensions]
\label{thm:matching-exact}
For every fixed isolate-free target $F$ and all sufficiently large $q$ (depending on $F$),
\[
  \R(G_q) = \TR(G_q) = \min_{P \to G_q} \TR(P) = 3q + h + \tau - 1.
\]
Moreover, every profile that takes all $q$ edges of $M_q$ before the edges of $F$ attains this exact value.
\end{theorem}

Thus adding enough independent edges to the bowtie completely erases its gap: $\R(B \sqcup M_q) = \TR(B \sqcup M_q) = 3q + 7$ for all sufficiently large~$q$, even though $\R(B) = 9 < 10 = \TR(B)$. Yet if we instead build the high-chromatic core $F$ \emph{first}, every subsequent link contains $F$ and is forced into a single colour by a $(\chi-1)$-partite colouring in the opposite colour.

\begin{theorem}[Maximum prescribed-profile threshold for matching extensions]
\label{thm:profile-limit}
For every fixed isolate-free target $F$, set $c = \max\{3, \sqrt{\chi-1}\}$. Then
\[
  \lim_{q\to\infty} \frac{\max_{P \to G_q} \TR(P)}{q} = c,
\]
and every profile that takes all edges of $F$ first attains this limit.
\end{theorem}

Comparing Theorems~\ref{thm:matching-exact} and~\ref{thm:profile-limit} reveals a phase transition at $\chi(F) = 10$: for $\chi \le 10$ the best and worst profiles share the same leading coefficient~$3$, whereas for $\chi \ge 11$ they diverge, and the ratio $\max_P \TR(P) / \min_P \TR(P)$ is unbounded over all targets (for example, for $F = K_{26}$ the matching-first threshold is $3q+50$ eventually while the clique-first threshold is $(5+o(1))q$).

One might suspect that this extreme sensitivity to the profile is merely an artifact of the disconnected links in $F \sqcup M_q$. Our final theorem shows that requiring every link of every profile to be \emph{connected} does not prevent arbitrarily large multiplicative gaps between profiles.

\begin{theorem}[Arbitrary separation between connected profiles]
\label{thm:connected-profiles}
For every $A > 0$, there exist a connected graph $G$ and two prescribed profiles $P, P' \to G$, every link of both profiles being connected, such that $\TR(P') > A\,\TR(P)$. Moreover, for each $A > 0$ there are arbitrarily large such examples of bounded maximum degree and bounded bandwidth (with the bounds depending only on~$A$).
\end{theorem}

\begin{figure}[!htbp]
\centering
\includegraphics[width=0.92\linewidth]{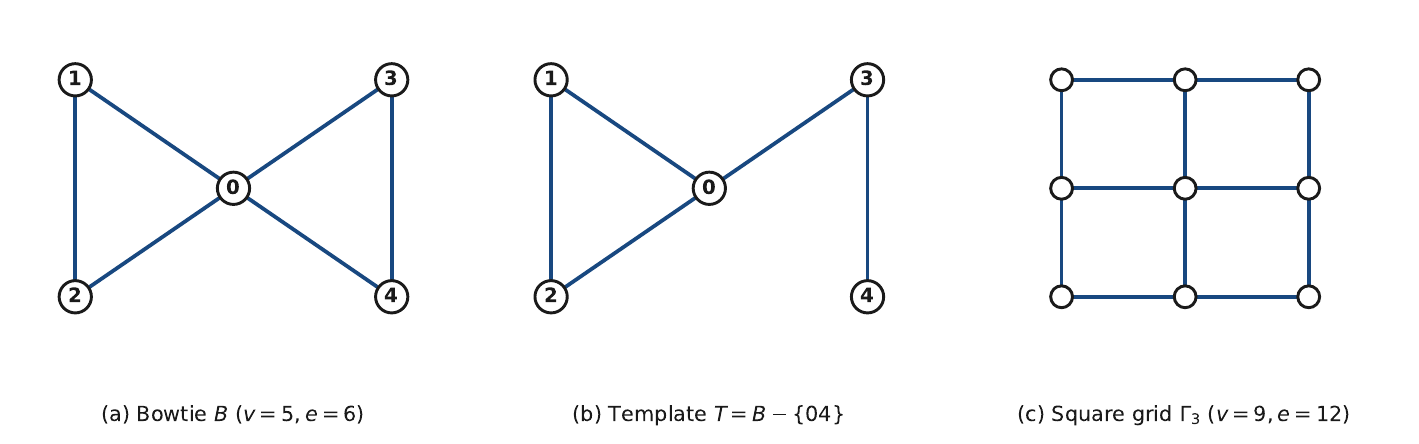}
\caption{The bowtie $B$ ($v=5, e=6$), its five-edge subgraph $T$ used in the upper-bound profile for $\TR(B) \le 10$, and the $3 \times 3$ square grid $\Gamma_3$ ($v=9, e=12$).}
\label{fig:targets}
\end{figure}

\paragraph{Organisation.}
Section~\ref{sec:bowtie} proves Theorem~\ref{thm:bowtie}. Section~\ref{sec:grid} establishes Theorem~\ref{thm:grid}, combining elementary lower bounds for $\R(\Gamma_3)\ge 12$ and $\TR(\Gamma_3)\ge 14$ with two independent enumerations proving $\R(\Gamma_3)\le 12$. Section~\ref{sec:degree} proves Theorem~\ref{thm:degree} and Corollary~\ref{cor:ladders-grids}. Section~\ref{sec:ladder} proves the sharp upper bound for two-row ladders (Theorem~\ref{thm:ladder}). Section~\ref{sec:matching-profiles} establishes Theorems~\ref{thm:matching-exact} and~\ref{thm:profile-limit} for matching extensions $F\sqcup M_q$. Section~\ref{sec:connected-profiles} proves Theorem~\ref{thm:connected-profiles} for connected profiles. Finally, Section~\ref{sec:repro} summarises the Lean~4.19.0 formalisations, reproduction commands, and archival links.

\section{The Bowtie: Exact Value, Minimality, and Uniqueness}
\label{sec:bowtie}

Throughout this section, let $B$ be the bowtie on vertices $\{0,1,2,3,4\}$ with triangles $012$ and $034$ (Figure~\ref{fig:targets}(a)). For fans $F_n = K_1 + nK_2$, Lin and Li~\cite{LinLi2009} proved $\R(F_2, F_n) = 4n+1$ for $n \ge 2$; taking $n=2$ gives $\R(B) = 9$, a value already included in Burr's classification of graphs with at most six edges~\cite{Burr1983} and independently confirmed by our enumerations below. (For the lower bound on $K_8$, two blue copies of $K_4$ with all crossing edges red avoid~$B$.)

\subsection{Lower bound: \texorpdfstring{$\TR(B) \ge 10$}{TR(B) >= 10}}

\begin{proposition}
\label{prop:bowtie-lower}
$\TR(B) \ge 10$.
\end{proposition}

\begin{proof}
Partition $V(K_9)$ into sets $A$ and $C$ with $|A| = 5$ and $|C| = 4$. Colour every edge within $A$ or within $C$ blue, and every edge between $A$ and $C$ red.

Because $B$ consists of two edge-disjoint triangles sharing one vertex, deleting any single edge leaves the other triangle intact, preserves connectivity, and leaves no isolated vertex. Hence both $B$ and every five-edge subgraph of $B$ are connected, have five vertices, and contain a triangle.

In this colouring of $K_9$, the red subgraph is the complete bipartite graph $K_{5,4}$, which is triangle-free. Thus both the terminal link $G_6 \cong B$ and its predecessor $G_5$ in any Ramsey chain with target $B$ must be blue. The blue subgraph is $K_5 \sqcup K_4$. Since $G_6$ and $G_5$ are connected and have five vertices, neither can intersect the $K_4$ component, so both lie inside the blue $K_5$ on~$A$. However, $G_6$ and $G_5$ are edge-disjoint and require $6 + 5 = 11$ edges, whereas $e(K_5) = 10$, a contradiction. Therefore $\TR(B) \ge 10$.
\end{proof}

\subsection{Upper bound: \texorpdfstring{$\TR(B) \le 10$}{TR(B) <= 10}}

Let $T = B - \{04\}$ be the five-edge graph formed by a triangle with a path of length~$2$ attached at one vertex (Figure~\ref{fig:targets}(b)). We prove the stronger prescribed-profile bound $\TR(K_2, P_3, P_4, P_5, T, B) = 10$.

\begin{lemma}
\label{lem:host-T}
Let $H = K_9 - 2K_2$ be the graph obtained from $K_9$ by deleting two vertex-disjoint edges. Every red--blue edge-colouring of $H$ contains a monochromatic copy of~$T$.
\end{lemma}

\begin{proof}[Verification]
We establish Lemma~\ref{lem:host-T} by two independent methods in~\cite{TargetRamseyV3}:
\begin{enumerate}
  \item \emph{Direct backtracking verifier} (\texttt{five-edge-certificates/bowtie-upper.mjs}): Fix $V(H) = \{0,\dots,8\}$ with deleted edges $01$ and $23$. The program enumerates all $5{,}540$ distinct copies of $T$ in $H$ and searches for a $2$-colouring that leaves every copy bichromatic, using unit propagation (when four edges of a copy share a colour, the fifth is forced to the opposite colour) and binary branching. Every branch terminates in a contradiction.
  \item \emph{Kernel-checked Lean~4.19.0 certificate} (\texttt{five-edge-certificates/upper-formal/}): A generator produces a binary decision tree with $3{,}937$ internal edge-query nodes and $3{,}938$ leaves, where each leaf specifies five distinct vertices in $\{0,\dots,8\}$ forming a copy of $T$ avoiding $\{01, 23\}$ and a colour $c \in \{\mathrm{true}, \mathrm{false}\}$. The file \texttt{HostProof.lean} proves by structural induction on the tree that if the Boolean checker \texttt{check} accepts a tree, then every function $\mathrm{colour} : \mathrm{Edge} \to \mathrm{Bool}$ admits a valid monochromatic placement of~$T$. The file \texttt{HostCertificate.lean} then verifies \texttt{check certificate [] [] = true} by Lean's kernel reduction (\texttt{decide}), yielding the universally quantified theorem \texttt{forcesTriangleWithTail}. \qedhere
\end{enumerate}
\end{proof}

\begin{proposition}
\label{prop:bowtie-upper}
Every red--blue colouring of $K_{10}$ contains a Ramsey chain realising the profile $(K_2, P_3, P_4, P_5, T, B)$. Consequently, $\TR(B) \le 10$.
\end{proposition}

\begin{proof}
Fix any red--blue colouring of $K_{10}$. Since $\R(B) = 9 < 10$~\cite{LinLi2009}, there is a monochromatic copy $G_6 \cong B$; reserve its six edges. Remove the central vertex (of degree~$4$ in $G_6$) from $K_{10}$. On the remaining nine vertices, the only reserved edges are the two edges opposite the hub in the two triangles of $G_6$, which form a $2K_2$ matching. By Lemma~\ref{lem:host-T}, the unreserved subgraph $K_9 - 2K_2$ contains a monochromatic copy $G_5 \cong T$, edge-disjoint from $G_6$. Reserve the five edges of $G_5$. Note that $T \subset B$ and $P_5 \subset T$ (deleting $01$ from $T$ leaves the spanning path $1\text{--}2\text{--}0\text{--}3\text{--}4$).

Returning to all ten vertices, $45 - 11 = 34$ edges remain unreserved, so at least $17$ unreserved edges have the same colour. By the path extremal theorem of Erd\H{o}s and Gallai~\cite{ErdosGallai1959}, any $v$-vertex graph with more than $\frac{3}{2}v$ edges contains $P_5$; here $17 > 15 = \frac{3}{2} \cdot 10$. For completeness, we include a short proof: repeatedly delete vertices of degree at most~$1$ (each deletion preserves $e > \frac{3}{2}v$). Summing over components, some remaining component has $e' > \frac{3}{2}v'$ and minimum degree at least~$2$. This component satisfies $v' \ge 5$, since $\binom{v'}{2} \le \frac{3}{2}v'$ for $v' \le 4$. Because the minimum degree is at least~$2$, a longest path $Q$ in this component has at least $3$ vertices, and all neighbours of its endpoints lie on $Q$. If $v(Q) \le 4$, then $Q$ closes into a triangle when $v(Q) = 3$, and into a $C_4$ when $v(Q) = 4$ (directly if its endpoints are adjacent, and otherwise because both endpoints are adjacent to both interior vertices). Connectivity then supplies an edge from a vertex outside $Q$ to this cycle, extending $Q$ to a longer path, a contradiction. Hence the majority colour contains an unreserved copy $G_4 \cong P_5$.

After reserving $G_4$, there remain $34 - 4 = 30$ unreserved edges, so one colour has at least $15$ edges. In any $P_4$-free graph every nontrivial component is a star or a triangle, so the number of edges is at most the number of vertices ($10 < 15$). Thus we obtain an unreserved monochromatic $G_3 \cong P_4$. After reserving $G_3$, there remain $27$ unreserved edges, so one colour has at least $14$ edges. Since a matching on $10$ vertices has at most $5 < 14$ edges, that colour contains an unreserved copy $G_2 \cong P_3$. Finally, any of the $25$ remaining unreserved edges gives $G_1 \cong K_2$.
\end{proof}

\begin{remark}[Independent catalogue verification]
As an independent check of $\TR(B) \le 10$~\cite{TargetRamseyV3}, \texttt{bowtie.mjs} reads Brendan McKay's complete catalogue \texttt{graph9.g6} of all $274{,}668$ unlabelled graphs on $9$ vertices (independently checked for canonical distinctness and verified against Burnside's lemma by \texttt{catalogue.mjs}). It confirms that every $9$-vertex colouring contains a monochromatic $B$ (re-verifying $\R(B) \le 9$), finds and verifies edge by edge a chain realising $(K_2, P_3, P_4, P_5, T, B)$ in $274{,}666$ of the $274{,}668$ graphs, and checks all $2^9 = 512$ one-vertex extensions of each of the remaining $2$ graphs to $K_{10}$, finding a verified chain in all $1{,}024$ extensions.
\end{remark}

\subsection{Minimality over all graphs with \texorpdfstring{$v(G) \le 4$ or $e(G) \le 5$}{v(G) <= 4 or e(G) <= 5}}

Chartrand and Zhang~\cite[Theorems~1.4, 1.5, 2.2, 3.1, and Section~4]{ChartrandZhang2026JCMCC} proved $\TR(G) = \R(G)$ for every isolate-free graph $G$ with $e(G) \le 4$, for $K_4$, and for the matchings $kK_2$ with $2 \le k \le 5$. They also proved $\TR(G) = \R(G) = 6$ for the \emph{banner} $H_{\mathrm{ban}}$ (a $4$-cycle with one pendant edge)~\cite[pp.~28--30, Fig.~3]{ChartrandZhang2026BICA}. Since every isolate-free graph with $v(G) \le 4$ either has $e(G) \le 5$ or is $K_4$, proving $\TR(G) = \R(G)$ for all isolate-free graphs with $e(G) = 5$ establishes part~(1) of Theorem~\ref{thm:bowtie}.

\begin{proposition}
\label{prop:five-edges}
Every isolate-free graph $G$ with $e(G) = 5$ (connected or disconnected) satisfies $\TR(G) = \R(G)$.
\end{proposition}

\begin{proof}
Up to isomorphism, there are $26$ isolate-free graphs with $5$ edges (enumerated constructively from $K_2$ by iteratively adding one edge with $0, 1$, or $2$ new vertices and canonicalising over all edge orderings and orientations in \texttt{five-edge-certificates/five.mjs}). Two of these---$5K_2$ and the banner---are already settled by Chartrand and Zhang~\cite{ChartrandZhang2026BICA,ChartrandZhang2026JCMCC}.

For each of the remaining $24$ graphs $G$, the \href{https://github.com/Crazykimwipe/target-ramsey-counterexamples/blob/v3.0.0/five-edge-certificates/five-certificates.json}{versioned certificate file} records the following data:
\begin{enumerate}
  \item an integer $n \in \{7, 8, 9, 10, 11, 12\}$ and an explicit red--blue colouring of $K_{n-1}$ (two red cliques partitioning the vertices, a single red clique with all other edges blue, or the $3 \times 3$ rook graph on $K_9$) verified by exhaustive injective-embedding search to avoid a monochromatic $G$, proving $\R(G) \ge n$;
  \item a four-edge subgraph $F \subset G$ obtained by deleting one edge of $G$, and a vertex subset $S \subseteq \{0,\dots,n-1\}$ of size at most~$9$.
\end{enumerate}
In every case $v(G) \le n$. Given any red--blue colouring of $K_{\R(G)}$, fix a monochromatic copy $G_5 \cong G$, extend its vertex set to $n$ vertices labelled so that $G_5$ agrees with the certificate, and reserve the five edges of $G_5$. Using the same unit-propagation and branching routine as in Lemma~\ref{lem:host-T}, \texttt{five.mjs} verifies that every red--blue colouring of the complete graph on $S$ minus the reserved edges inside $S$ contains a monochromatic copy $G_4 \cong F$. Reserve the four edges of~$G_4$.

The remaining three links are constructed directly:
\begin{itemize}
  \item \emph{Case $n \ge 8$ (22 targets):} The verifier confirms that $F$ contains at least one graph $T_3 \in \{P_4, K_{1,3}, P_3 \sqcup K_2\}$. We claim that any graph $J$ on $n \ge 6$ vertices with $e(J) > n$ contains every such $T_3$:
  \begin{itemize}
    \item If $J$ is $K_{1,3}$-free, then $\Delta(J) \le 2$, so $e(J) \le n$.
    \item If $J$ is $P_4$-free, every nontrivial component of $J$ is a star or a triangle, so $e(J) \le n$.
    \item If $J$ contains a $P_4$ ($u_1 u_2 u_3 u_4$) and avoids $P_3 \sqcup K_2$, then no edge has both endpoints outside $\{u_1,u_2,u_3,u_4\}$, no edge joins an outside vertex $w$ to $u_1$ or $u_4$ (else $w u_1$ is disjoint from $u_2 u_3 u_4$), and no edge joins $w$ to $u_2$ or $u_3$ (else $w u_2 u_1$ is disjoint from $u_3 u_4$). Thus every edge lies inside $\{u_1,u_2,u_3,u_4\}$, giving $e(J) \le 6 \le n$.
  \end{itemize}
  After reserving $G_5$ and $G_4$, there remain $\binom{n}{2} - 9 > 2n$ unreserved edges for $n \ge 8$, so one colour has more than $n$ edges and supplies $G_3 \cong T_3$.
  \item \emph{Case $n = 7$ (2 targets, graph6 codes \texttt{E?bo} and \texttt{E?qo}):} In both cases $F$ is the $5$-vertex tree with degree sequence $(3,2,1,1,1)$, which contains all three graphs $P_4$, $K_{1,3}$, and $P_3 \sqcup K_2$. After reserving $G_5$ and $G_4$, $\binom{7}{2} - 9 = 12$ edges remain, so one colour has at least $6$ edges. Since a matching on $7$ vertices has at most $3$ edges, that colour contains a $P_3$. At most $3$ edges lie on those three vertices, so another edge of that colour has an endpoint outside the $P_3$; it forms $P_3 \sqcup K_2$ if disjoint, $K_{1,3}$ if incident to the centre, or $P_4$ if incident to an endpoint. In every case we obtain an unreserved monochromatic $G_3 \subset F$.
\end{itemize}
Every $T_3 \in \{P_4, K_{1,3}, P_3 \sqcup K_2\}$ contains $P_3$. After reserving $G_3$, there remain $\binom{n}{2} - 12 > 2\lfloor n/2 \rfloor$ unreserved edges for all $n \ge 7$, so one colour exceeds the maximum matching size $\lfloor n/2 \rfloor$ and supplies $G_2 \cong P_3$. Any remaining unreserved edge supplies $G_1 \cong K_2$.
\end{proof}

\begin{remark}
As an independent check, \texttt{five-edges.mjs}~\cite{TargetRamseyV3} handles $5K_2$ via~\cite[Theorem~1.5]{ChartrandZhang2026JCMCC} and processes every other five-edge target $G$ (each of which has at most nine vertices) directly against the $9$-vertex catalogue. Starting at $v(G)$ and stepping through orders below $9$, the program either exhibits a chain in every colouring (proving $\TR(G) = \R(G)$) or finds an avoiding colouring and advances. For targets reaching order $9$, the preceding step yields $\R(G) \ge 9$, and the catalogue check verifies that every colouring of $K_9$ containing a monochromatic $G$ also contains a chain with target $G$. Extending a monochromatic copy of $G$ in $K_{\R(G)}$ to nine vertices then gives $\TR(G) = \R(G)$, even when $\R(G) > 9$.
\end{remark}

\subsection{Uniqueness at \texorpdfstring{$(v,e) = (5,6)$}{(v,e) = (5,6)}}

\begin{proposition}
\label{prop:uniqueness}
Up to isomorphism, there are five isolate-free graphs with $5$ vertices and $6$ edges. Every one other than the bowtie $B$ satisfies $\TR(G) = \R(G)$.
\end{proposition}

\begin{proof}
Let $G$ be an isolate-free graph with $v(G) = 5$ and $e(G) = 6$. Any disconnected isolate-free graph on $5$ vertices has component sizes $3$ and $2$, hence at most $\binom{3}{2} + 1 = 4$ edges, so $G$ is connected. A spanning tree leaves two additional edges, creating at least two distinct cycles. If $G$ contains a $C_5$, its sixth edge is a chord creating a $C_4$. If $G$ is $C_4$-free, then every cycle in $G$ must be a triangle; two triangles sharing an edge would form a $C_4$, so they must share a single vertex, using all $6$ edges and giving $G \cong B$.

In every other case $G$ contains a $C_4$, and by connectivity the fifth vertex has a neighbour on it, so $G$ is obtained from the banner $H_{\mathrm{ban}}$ by adding one of its five non-edges. Up to symmetry of $H_{\mathrm{ban}}$, this yields exactly four pairwise non-isomorphic graphs:
\begin{itemize}
  \item $K_{2,3}$ (joining the pendant vertex to the opposite vertex of the $C_4$, bipartite with degree sequence $(3,3,2,2,2)$);
  \item the house graph (joining the pendant vertex to an adjacent vertex of the $C_4$, non-bipartite with degree sequence $(3,3,2,2,2)$);
  \item $K_4 - e$ with a pendant edge attached to a vertex of degree~$3$ (degree sequence $(4,3,2,2,1)$); and
  \item $K_4 - e$ with a pendant edge attached to a vertex of degree~$2$ (degree sequence $(3,3,3,2,1)$).
\end{itemize}
Together with the bowtie $B$ (degree sequence $(4,2,2,2,2)$), these form all five isomorphism classes, as is also confirmed by \texttt{uniqueness.mjs}~\cite{TargetRamseyV3}.

We next show $\R(G) \ge 9$ for all four non-bowtie graphs~$G$:
\begin{itemize}
  \item If $G$ is non-bipartite (three cases), consider the colouring of $K_8$ consisting of two blue copies of $K_4$ with all crossing edges red. The red graph $K_{4,4}$ is bipartite and avoids $G$, while each blue component has order $4 < 5 = v(G)$ and avoids the connected graph~$G$. Hence $\R(G) \ge 9$.
  \item If $G$ is bipartite, then $G \cong K_{2,3}$. Identify $V(K_9)$ with $\mathbb{Z}_3 \times \mathbb{Z}_3$ and colour an edge red if its endpoints share a row or column (the $3 \times 3$ rook graph), and blue otherwise. In the red graph, any two vertices in the same row or column have $1$ common neighbour, and any two in different rows and columns have $2$ common neighbours, so there is no red $K_{2,3}$. The invertible linear map $(x,y) \mapsto (x+y, x-y) \pmod 3$ maps pairs agreeing in one coordinate to pairs disagreeing in both, so the blue graph is isomorphic to the red graph and also avoids $K_{2,3}$. Thus $\R(K_{2,3}) \ge 10 > 9$.
\end{itemize}

Finally, let $G$ be any of the four non-bowtie graphs and fix a red--blue colouring of $K_{\R(G)}$. Take a monochromatic copy $G_6 \cong G$. Since $G$ is not $K_5$, it has two non-adjacent vertices, so its remaining three vertices form a vertex cover $U$ of $G_6$ of size at most~$3$. Deleting $U$ from $K_{\R(G)}$ leaves a clique of order at least $\R(G) - 3 \ge 6$ containing no edge of $G_6$. Because $\TR(H_{\mathrm{ban}}) = 6$~\cite{ChartrandZhang2026BICA}, this clique contains a Ramsey chain $G_1,\dots,G_5$ with target $G_5 \cong H_{\mathrm{ban}}$, edge-disjoint from $G_6$. Since $H_{\mathrm{ban}} \subset G$, appending $G_6$ yields a Ramsey chain with target~$G$, so $\TR(G) = \R(G)$.
\end{proof}

Combining Propositions~\ref{prop:bowtie-lower}, \ref{prop:bowtie-upper}, \ref{prop:five-edges}, and~\ref{prop:uniqueness} completes the proof of Theorem~\ref{thm:bowtie}.

\section{The First Square Grid with a Target Ramsey Gap}
\label{sec:grid}

Let $\Gamma_t = P_t \boxprod P_t$ for $t \ge 2$. For $t = 2$, $\Gamma_2 \cong C_4$ has four edges, so $\R(\Gamma_2) = \TR(\Gamma_2) = 6$~\cite{ChartrandZhang2026JCMCC}. To prove Theorem~\ref{thm:grid}, it remains to show $\R(\Gamma_3) = 12$ and $\TR(\Gamma_3) \ge 14$.

\subsection{Lower bounds: \texorpdfstring{$\R(\Gamma_3) \ge 12$ and $\TR(\Gamma_3) \ge 14$}{R(Gamma\_3) >= 12 and TR(Gamma\_3) >= 14}}

\begin{proposition}
\label{prop:grid-lowers}
The $3 \times 3$ square grid $\Gamma_3$ satisfies $\R(\Gamma_3) \ge 12$ and $\TR(\Gamma_3) \ge 14$.
\end{proposition}

\begin{proof}
\emph{Ordinary Ramsey lower bound.} Partition $V(K_{11})$ into sets of sizes $8$ and $3$. Colour edges within each part blue and edges between the parts red. The grid $\Gamma_3$ is connected and has $9$ vertices, so it cannot lie in either blue component ($K_8$ or $K_3$). Its bipartition classes have sizes $5$ and $4$, whereas the red graph is $K_{8,3}$, whose smaller class has size $3 < 4$; hence $\Gamma_3$ cannot embed into the red graph either. Therefore $\R(\Gamma_3) \ge 12$.

\emph{Target Ramsey lower bound.} Since $e(\Gamma_3) = 12$, any Ramsey chain with target $\Gamma_3$ uses $1 + 2 + \dots + 12 = 78 = \binom{13}{2}$ edges. On $K_{13}$, choose a vertex $v_0$, colour all $12$ edges incident with $v_0$ red, and colour all remaining $\binom{12}{2} = 66$ edges blue. Suppose for contradiction that this colouring contains a Ramsey chain $G_1,\dots,G_{12}$ with target $\Gamma_3$. Every edge of $K_{13}$ must be used, so all $12$ red edges must be covered by the red links of the chain. Because the red subgraph is the star $K_{1,12}$, every red link $G_i$ is a star $K_{1,i}$. Since $G_i$ embeds into $\Gamma_3$ and $\Delta(\Gamma_3) = 4$, each red link has size $i \le 4$. As the link sizes are pairwise distinct, the red links cover at most $1 + 2 + 3 + 4 = 10 < 12$ red edges, a contradiction. Hence $\TR(\Gamma_3) \ge 14$.
\end{proof}

\subsection{Upper bound: \texorpdfstring{$\R(\Gamma_3) \le 12$}{R(Gamma\_3) <= 12}}

\begin{proposition}
\label{prop:grid-upper}
Every red--blue colouring of $K_{12}$ contains a monochromatic copy of $\Gamma_3$. Consequently, $\R(\Gamma_3) = 12$.
\end{proposition}

\begin{proof}[Computational proof]
Represent a red--blue colouring of $K_n$ by its red graph $G$, with colour names fixed (so colourings are identified up to vertex permutation only, not complementation). Let $\mathcal{F}_n$ denote the set of isomorphism classes of $n$-vertex graphs $G$ such that neither $G$ nor its complement $\overline{G}$ contains $\Gamma_3$ as a subgraph. Note that $\mathcal{F}_n$ is hereditary: deleting any vertex from a graph in $\mathcal{F}_n$ yields a graph in $\mathcal{F}_{n-1}$. The standalone enumerator computes the counts in Table~\ref{tab:grid-counts} (where every graph on at most $8$ vertices trivially avoids the $9$-vertex grid), and a second implementation independently confirms the counts for $9 \le n \le 12$~\cite{TargetRamseyV3}. In particular, $|\mathcal{F}_{12}| = 0$, proving $\R(\Gamma_3) \le 12$.

\begin{table}[!htbp]
\centering
\caption{Number of isomorphism classes of $n$-vertex red--blue colourings (colour names fixed) avoiding a monochromatic $3 \times 3$ grid $\Gamma_3$. Both enumerators independently verify the counts for $9 \le n \le 12$.}
\label{tab:grid-counts}
\begin{tabular}{@{}rrrrrrrrrrrr@{}}
\toprule
$n$ & $2$ & $3$ & $4$ & $5$ & $6$ & $7$ & $8$ & $9$ & $10$ & $11$ & $12$ \\
\midrule
$|\mathcal{F}_n|$ & $2$ & $4$ & $11$ & $34$ & $156$ & $1{,}044$ & $12{,}346$ & $71{,}790$ & $55{,}158$ & $4{,}518$ & $0$ \\
\bottomrule
\end{tabular}
\end{table}

\paragraph{Method 1: Standalone minimum-red-degree extension (\texttt{square-grids/enumerate.cpp}).}
Starting from $\mathcal{F}_1 = \{K_1\}$, the program constructs $\mathcal{F}_n$ from $\mathcal{F}_{n-1}$ by adjoining a new vertex $z$ and testing all subsets $N \subseteq V(G)$ of red neighbours of $z$ for which $z$ attains the minimum red degree in $G' = G +_N z$.
\begin{itemize}
  \item \emph{Exhaustiveness:} Every $H \in \mathcal{F}_n$ has a vertex $v$ of minimum red degree; deleting $v$ yields $H - v \in \mathcal{F}_{n-1}$, isomorphic to a unique representative $G \in \mathcal{F}_{n-1}$. Under that isomorphism, $H$ is recovered among the minimum-degree extensions of $G$.
  \item \emph{Grid detection and witness pruning:} For each candidate $G'$, \texttt{GridFinder} searches for an injective map $\phi : \{0,1,2\}^2 \to V(G')$ preserving all $12$ grid edges in $G'$ or $\overline{G'}$, and rechecks every positive witness $\phi$ directly against Manhattan distance~$1$ on $\{0,1,2\}^2$. Because the parent $G$ avoids $\Gamma_3$, the new vertex $z$ must lie in $\phi(\{0,1,2\}^2)$. Only the edges incident with $z$ that are used by $\phi$ constrain its validity, so every other neighbourhood $N'$ agreeing with $N$ on those edges shares the same witness and is pruned.
  \item \emph{Canonicalisation and termination at $n=12$:} For $n \le 11$, surviving graphs are deduplicated by adjacency codes. Ordered partition refinement and the choice of cell for individualisation are invariant under relabelling; the search branches over all choices in that cell (keeping one representative per class of interchangeable twins, whose swap is an automorphism), so isomorphic graphs produce the same set of leaf codes and the same minimum. Since each code encodes an adjacency matrix, equal codes imply isomorphism. At $n=12$ the program aborts with an error if any extension survives before deduplication; thus the clean exit with $0$ survivors depends only on earlier deduplication preserving at least one representative of each isomorphism class.
\end{itemize}

\paragraph{Method 2: \texttt{nauty} and Hall's condition.}
Brendan McKay's \texttt{geng} (from \texttt{nauty} 2.9.3~\cite{McKayPiperno2014}, verified against its pinned SHA-256 digest) generates unlabelled graphs by canonical augmentation~\cite{McKay1998}, calling a custom C pruning callback in \path{square-grids/grid_prune.c}. For $n \ge 9$, the callback tests for $\Gamma_3$ in both $G$ and $\overline{G}$ via the following characterisation: a graph contains $\Gamma_3$ if and only if there exist a centre vertex $h$, four distinct neighbours $a,b,c,d \in N(h)$, and one of the three cyclic orderings of $\{a,b,c,d\}$---say $(a,b,c,d)$---such that the four common-neighbourhood sets
\[
  C_{ab} = N(a)\cap N(b)\cap R,\quad
  C_{bc} = N(b)\cap N(c)\cap R,\quad
  C_{cd} = N(c)\cap N(d)\cap R,\quad
  C_{da} = N(d)\cap N(a)\cap R
\]
(where $R = V \setminus \{h,a,b,c,d\}$) admit a system of distinct representatives (the four corners of the grid). By Hall's marriage theorem, this holds if and only if all $2^4 - 1 = 15$ nonempty subfamilies satisfy the union-size condition, which \texttt{four\_representatives} evaluates on bitmasks. Because containing a monochromatic $\Gamma_3$ is monotone under vertex addition, pruning is exact. Running \texttt{gridg} at $n = 9, 10, 11, 12$ reproduces and verifies the counts $71{,}790$, $55{,}158$, $4{,}518$, and $0$, and the release archives all $4{,}518$ eleven-vertex representatives in \texttt{square-grids/critical11.g6}.
\end{proof}

\section{Bounded-Degree Lower Bound and Asymptotic Corollaries}
\label{sec:degree}

We now generalise the star-cut argument of Proposition~\ref{prop:grid-lowers} to arbitrary graphs of bounded maximum degree. Intuitively, instead of colouring the edges incident to a single vertex $v_0$ red, we colour every edge touching a set $U$ of $r$ vertices red and leave a blue clique on the remaining $n-r$ vertices. Because every red link embeds into $G$ and every edge of a red link touches~$U$, no red link can have more than $Dr$ edges. Balancing the wasted red capacity against the blue clique size selects $r \approx n/(D^2+1)$, shrinking the usable edge fraction of $K_n$ by $D^2/(D^2+1)$.

\begin{proof}[Proof of Theorem~\ref{thm:degree}]
Let $G$ be an isolate-free graph with $m = e(G) \ge 1$ and $\Delta(G) \le D$ ($D \ge 1$). Fix any integer $n \ge \TR(G)$ and any integer $r$ with $0 \le r \le n$. Choose a subset $U \subseteq V(K_n)$ of size~$r$, colour every edge incident with at least one vertex of $U$ red, and colour all remaining edges (forming a clique of order $n-r$ on $V(K_n) \setminus U$) blue.

Because $n \ge \TR(G)$, this colouring contains a Ramsey chain $G_1,\dots,G_m$ with target $G$, using $m(m+1)/2$ distinct edges in links of sizes $1,\dots,m$. Every red link $G_i$ embeds into $G$, so $\Delta(G_i) \le D$, and every edge of $G_i$ has at least one endpoint in $U$. Summing degrees in $G_i$ over $U \cap V(G_i)$ yields
\[
  e(G_i) \le \sum_{u \in U \cap V(G_i)} d_{G_i}(u) \le Dr.
\]
(More sharply, $Dr$ may be replaced by the maximum number of edges of $G$ incident with a set of at most $r$ vertices.) Since the red links have pairwise distinct sizes in $\{1,\dots,Dr\}$, they contain at most $\sum_{j=1}^{Dr} j = Dr(Dr+1)/2$ edges in total. The blue links are pairwise edge-disjoint subgraphs of the blue $K_{n-r}$, so they use at most $\binom{n-r}{2} = (n-r)(n-r-1)/2$ edges. Summing both bounds and multiplying by~$2$ gives, for every integer $0 \le r \le n$,
\begin{equation}
\label{eq:capacity}
  m(m+1) \le (n-r)(n-r-1) + Dr(Dr+1).
\end{equation}

Now take $n = \TR(G)$ and set $q = D^2 + 1$. Write $n = qr + s$ with $r = \lfloor n/q \rfloor \in [0,n]$ and $0 \le s < q$. Direct expansion gives the identity
\begin{equation}
\label{eq:identity}
  D^2 n^2 - q\bigl[(n-r)(n-r-1) + Dr(Dr+1)\bigr] = qD(D-1)r + s(q-s).
\end{equation}
Since $D \ge 1$, $r \ge 0$, and $0 \le s < q$, both terms on the right-hand side of~\eqref{eq:identity} are nonnegative. Combining~\eqref{eq:capacity} and~\eqref{eq:identity} yields
\[
  (D^2+1)m(m+1) = qm(m+1) \le q\bigl[(n-r)(n-r-1) + Dr(Dr+1)\bigr] \le D^2 n^2 = D^2 \TR(G)^2. \qedhere
\]
\end{proof}

\begin{remark}
For small targets, choosing $r$ directly in~\eqref{eq:capacity} can beat~\eqref{eq:deg-bound}. For $\Gamma_3$ ($m=12$, $D=4$), $n=13$ violates~\eqref{eq:capacity} at $r=1$, since $156 > 132 + 20 = 152$. This gives $\TR(\Gamma_3) \ge 14$, whereas~\eqref{eq:deg-bound} yields only $\TR(\Gamma_3) \ge 13$.
\end{remark}

\begin{proof}[Proof of Corollary~\ref{cor:ladders-grids}]
Mota, S\'ark\"ozy, Schacht, and Taraz~\cite[Corollary~1.4]{MotaSarkozySchachtTaraz2015} proved that the $2$-colour Ramsey number of the $a \times b$ grid $G_{a,b} = P_a \boxprod P_b$ satisfies $\R(G_{a,b}) = (3/2 + o(1))ab$ as $ab \to \infty$, including when $a$ is fixed; only the upper bound is needed below. Likewise, for fixed $d \ge 2$, the $d$-dimensional grid $\Gamma_{d,t} = P_t^{\boxprod d}$ is bipartite with colour classes differing in size by at most~$1$, has maximum degree at most $2d$, and admits a lexicographic ordering of bandwidth at most $t^{d-1} = o(t^d)$, so~\cite[Theorem~1.2]{MotaSarkozySchachtTaraz2015} (cf.~\cite[eq.~(5)]{Lecomte2026}) gives $\R(\Gamma_{d,t}) \le (3/2 + o(1))t^d$.

\begin{enumerate}
  \item For the two-row ladder $L_t = P_2 \boxprod P_t$ ($t \ge 3$), we have $v(L_t) = 2t$, $m = e(L_t) = 3t - 2$, and $\Delta(L_t) = 3$. Applying Theorem~\ref{thm:degree} with $D = 3$ gives
  \[
    \TR(L_t) \ge \frac{\sqrt{10}}{3}\sqrt{(3t-2)(3t-1)} = \bigl(\sqrt{10} + o(1)\bigr)t.
  \]
  Meanwhile,~\cite[Corollary~1.4]{MotaSarkozySchachtTaraz2015} with $a=2$ and $b=t \to \infty$ gives $\R(L_t) = (3 + o(1))t$. Hence $\liminf_{t\to\infty} \TR(L_t)/\R(L_t) \ge \sqrt{10}/3 \approx 1.0541 > 1$. (By contrast, the edge-counting bound alone gives only $\TR(L_t) \ge 3t-1$, yielding a limiting ratio of at least~$1$.)
  \item For the square grid $\Gamma_t = P_t \boxprod P_t$, we have $m = 2t(t-1)$ and $D = 4$, so Theorem~\ref{thm:degree} gives $\TR(\Gamma_t) \ge (\sqrt{17}/2 - o(1))t^2$. Dividing by $\R(\Gamma_t) = (3/2 + o(1))t^2$ yields
  \[
    \liminf_{t\to\infty} \frac{\TR(\Gamma_t)}{\R(\Gamma_t)} \ge \frac{\sqrt{17}}{3} \approx 1.3744 > \frac{4}{3}.
  \]
  Similarly, for $\Gamma_{d,t} = P_t^{\boxprod d}$ with fixed $d \ge 2$, we have $m = d t^{d-1}(t-1)$ and $D = 2d$, whence $\liminf_{t\to\infty} \TR(\Gamma_{d,t})/\R(\Gamma_{d,t}) \ge \sqrt{4d^2+1}/3$. \qedhere
\end{enumerate}
\end{proof}

\section{The Sharp Upper Bound for the Two-Row Ladder}
\label{sec:ladder}

Corollary~\ref{cor:ladders-grids} supplies the lower bound $\TR(L_t) \ge (\sqrt{10}-o(1))t$ in Theorem~\ref{thm:ladder}. In this section we prove the matching upper bound $\TR(L_t) \le (\sqrt{10}+o(1))t$.

\paragraph{Proof overview and intuition.}
Recall how the lower bound arises in Theorem~\ref{thm:degree}: on $N \approx \sqrt{10}\,t$ vertices, the adversary selects a set $U$ of size $r \approx N/10$, colours all edges incident to $U$ red, and colours the remaining clique on $V \setminus U$ blue. Because $\Delta(L_t) = 3$, every red link has size at most $3r \approx \frac{3\sqrt{10}}{10}t$, so red can only absorb the \emph{short} links ($1 \le i \le 3r$), while blue must absorb all \emph{long} links ($3r < i \le 3t-2$).

Our upper bound mirrors this geometry in reverse on $N = \lceil C_1 t \rceil$ vertices ($C_1 > \sqrt{10}$), in three stages:
\begin{enumerate}
  \item \emph{Fractional allocation (Sections~\ref{subsec:template}--\ref{subsec:simultaneous}).} View the coloured host $K_N$ as a continuous weighted graph (a \emph{template}) and rescale the link index $i \in \{1,\dots,3t-2\}$ to a continuous ``time'' parameter $y \in [0, T]$ with $T = 1/\sqrt{10}$, representing the edge mass required by link~$i$. At each time $y$, we seek a monochromatic fractional subgraph of total mass $y$ whose per-vertex incidence (degree) does not exceed the vertex mass; integrated over $[0,T]$, the total load on each host edge must stay below its capacity. Guided by the extremal cut colouring, we split $[0,T]$ at a cutoff $u$ into a \emph{short interval} $[0,u]$ handled by one colour and a \emph{long interval} $(u,T]$ handled by the other. Using fractional matching LP duality, failure of both colour orders yields two dual ``price'' assignments satisfying the strict inequalities~\eqref{eq:failure}, which we rule out by a verified integer-interval branch-and-bound check (Lemma~\ref{lem:cert}).
  \item \emph{Reserving bridge links (Section~\ref{subsec:transfer}).} Cut the ladder $L_t$ into consecutive blocks $L_B$ of fixed length~$B$. Order the edges so that all internal edges of the blocks come first, and the $O(t/B)$ ``bridge'' rail edges between blocks come last. Because only $O(t/B)$ terminal links involve bridges, we reserve them first in descending order by finding monochromatic spanning ladders via the regularity lemma and the arrangeable blow-up lemma.
  \item \emph{Packing internal links via hypergraph matchings (Section~\ref{subsec:transfer}).} Every remaining (internal) link is a disjoint union of fixed-size $L_B$-blocks (plus at most one partial block). Projecting our fractional allocation onto a regular partition of the residual host specifies how many copies of $L_B$ to request for each link $i$ inside each regular pair. Finally, we convert these fractional block requests into genuinely pairwise edge-disjoint (and per-link vertex-disjoint) copies of $L_B$ simultaneously across all internal links using the pseudorandom hypergraph matching theorem of Ehard, Glock, and Joos~\cite{egj}.
\end{enumerate}

\subsection{Fractional allocation in a template}
\label{subsec:template}

A \emph{template} consists of a finite set of vertex classes with positive masses $p_j$ summing to~$1$, together with a red--blue colouring of every unordered pair of classes, including a diagonal pair $\{j,j\}$ for each class. Write $b_{ij} = p_i p_j$ for $i < j$ and $b_{jj} = p_j^2/2$ for the \emph{capacity} of each unordered pair (so the total capacity across all pairs is $\frac{1}{2}(\sum_j p_j)^2 = 1/2$). Call an unordered pair $h = \{i,j\}$ a \emph{type} and write $b_h = b_{ij}$.

Put $T = 1/\sqrt{10}$. An \emph{allocation} at time $y \in [0,T]$ is a nonnegative vector $v(y) = (v_h(y))_h$ such that:
\begin{itemize}
  \item $v(y)$ is supported on types of a single colour;
  \item its total mass is $\sum_h v_h(y) = y$; and
  \item its total incidence at every class $j$, namely $\sum_{i \neq j} v_{ij}(y) + 2v_{jj}(y)$, is at most $p_j$ (a diagonal contributes twice to its class's degree).
\end{itemize}
A measurable family $\{v(y) : y \in [0,T]\}$ of allocations is \emph{feasible} if
\begin{equation}
\label{eq:feas}
  9 \int_0^T v_h(y)\,dy \le b_h \qquad \text{for every type } h.
\end{equation}
The factor $9$ reflects the ratio between total edge demand and vertex degree in a ladder chain: there are $m \approx 3t$ links, each $L_B$-block uses $3B-2 \approx 3B$ edges per $B$ vertices on each side, and multiplying these two factors of~$3$ produces~$9$ (made precise in Section~\ref{subsec:transfer}).

Write $E_c = \sum_{h \in c} b_h$ for the total edge mass of colour $c \in \{R,B\}$, and let $\Delta_c$ be its \emph{maximum normalised degree}, i.e.\ the maximum over all classes $j$ of the total colour-$c$ capacity incident to $j$ divided by~$p_j$. Thus $E_R + E_B = 1/2$ and $\Delta_c \le 1$.

The total integrated demand over $[0,T]$ is $9 \int_0^T y\,dy = \frac{9}{2} T^2 = 9/20$. We will satisfy this demand by choosing a cutoff $u \in [0,T]$ and assigning the \emph{short interval} $[0,u]$ to one colour and the \emph{long interval} $(u,T]$ to the other. How can a static fractional subgraph $x = (x_h)$ of one colour (with $0 \le x_h \le b_h$, total mass $l = \sum_h x_h$, and normalised maximum degree at most~$d$) supply a time subinterval $[a,b] \subseteq [0,T]$ whose integrated demand $9\int_a^b y\,dy$ equals~$l$? Simply set $v_h(y) = (y/l)\,x_h$ for $y \in [a,b]$. Then $\sum_h v_h(y) = y$ and $9\int_a^b v_h(y)\,dy = x_h \le b_h$ hold automatically, while the incidence bound at class $j$ requires $(y/l)\cdot d p_j \le p_j$ for all $y \in [a,b]$, which holds if and only if $d \le l/b$. This immediately gives two clean sufficient conditions:
\begin{itemize}
  \item \emph{Long interval $(u,T]$:} here $b = T$, so a fractional subgraph of mass $l$ and normalised maximum degree at most $l/T$ can supply the long interval of integrated mass~$l$.
  \item \emph{Short interval $[0,u]$:} supplying integrated mass $q = 9\int_0^u y\,dy = \frac{9}{2}u^2$ gives $b = u = \sqrt{2q/9}$, so a fractional subgraph of mass $q$ and normalised maximum degree at most $q/u = 3\sqrt{q/2}$ suffices.
\end{itemize}

To test whether a given colour contains such a bounded-degree fractional subgraph, we use linear programming duality. Write $x_+ = \max(x,0)$. For a fixed colour, let $M(d)$ be the maximum total mass of a fractional subgraph of that colour with normalised maximum degree at most~$d$. Fractional matching duality (with vertex dual variables, or \emph{prices}, $\pi_j \ge 0$) gives
\[
  M(d) = \min_{\pi \ge 0} \{ d w + K \},
  \qquad
  w = \sum_j p_j \pi_j,
  \qquad
  K = \sum_{ij \text{ of this colour}} b_{ij}(1 - \pi_i - \pi_j)_+.
\]
Truncating $\pi_j$ at~$1$ can only decrease $dw$ without increasing $K$, so we may restrict to $0 \le \pi_j \le 1$. On each cell cut out by the hyperplanes $\pi_i + \pi_j = 1$ (including $2\pi_j = 1$ for diagonal types) and $0 \le \pi_j \le 1$, the objective is affine. At an extreme point of a minimising cell, consider the connected components of tight edge equations $\pi_i + \pi_j = 1$: any component containing a variable fixed at $0$ or $1$ propagates values in $\{0,1\}$; any component containing an odd cycle (including a tight diagonal $2\pi_j=1$, which is a $1$-cycle) forces $\pi_j = 1/2$ throughout; and an unanchored bipartite component would admit a two-sided alternating perturbation $\pm\varepsilon$, contradicting extremality. Hence the minimum is always attained by a \emph{half-integral} price assignment $\pi_j \in \{0, 1/2, 1\}$.

The next lemma guarantees that whenever one colour can cover the long interval with all of its mass, the other colour automatically covers the remaining short interval.

\begin{lemma}
\label{lem:cap}
Every colour of mass $E > 1/20$ contains a fractional subgraph of mass $q = E - 1/20$ with maximum normalised degree at most $d = 3\sqrt{q/2}$.
\end{lemma}

\begin{proof}
If $d \ge 1$, scaling every edge type of this colour by $q/E < 1$ yields mass $q$ and normalised maximum degree at most $(q/E)\Delta_c < 1 \le d$. Assume therefore that $d < 1$, and suppose for contradiction that $M(d) < q$. Choose a minimising half-integral price assignment $\pi \in \{0, 1/2, 1\}$. Let $s$ and $2z$ be the total masses of classes priced $1$ and $1/2$, respectively, set $w = s + z$, and write $U$ and $V$ for the zero-priced and half-priced class sets.

Counting internal edge mass once, the dual value is $dw + e(U,U) + e(U,V)/2 < q$. Since $q = 2d^2/9$, this forces $w < q/d = 2d/9 < 2/9$, so $k := d - 9w/2 > 0$. The total edge mass incident to the price-$1$ set is at most $s(1-s) + s^2/2 = s - s^2/2$, and $e(V,V) \le (2z)^2/2 = 2z^2$. Hence
\[
  E \le s - s^2/2 + 2z^2 + e(U,U) + e(U,V).
\]
We derive two upper bounds on $E - q$:
\begin{enumerate}
  \item Subtracting $dw + e(U,U) + e(U,V)/2 < q$ from the bound on $E$ and using $e(U,V)/2 \le \frac{1}{2}\cdot 2z(1-s-2z) = z - sz - 2z^2$ yields
  \[
    E - q < s - s^2/2 + z - sz - dw = w - \tfrac{1}{2}w^2 + z^2/2 - (9w/2 + k)w = w - 5w^2 - kw + z^2/2.
  \]
  \item Alternatively, $e(U,U) + e(U,V) \le 2\bigl(e(U,U) + e(U,V)/2\bigr) < 2(q - dw)$. Substituting $s = w-z$, $d = 9w/2 + k$, and $q = 2d^2/9 = \frac{9}{2}w^2 + 2kw + \frac{2}{9}k^2$ yields
  \[
    E - q < s - s^2/2 + 2z^2 + q - 2dw = w - 5w^2 + \tfrac{2}{9}k^2 - z(1-w) + \tfrac{3}{2}z^2.
  \]
\end{enumerate}
If $z^2/2 \le kw$, the first bound immediately gives $E - q < w - 5w^2 \le 1/20$. Otherwise $k < z^2/(2w) \le z/2$ (as $z \le w$), so the extra terms in the second bound are at most
\[
  \tfrac{2}{9}\cdot\tfrac{z^2}{4} - z(1-w) + \tfrac{3}{2}z^2 = z\bigl(-1 + w + \tfrac{14}{9}z\bigr) \le z\bigl(-1 + \tfrac{23}{9}w\bigr) \le 0,
\]
since $w < 2/9$. In both cases $E - q < w - 5w^2 \le 1/20$, contradicting $E - q = 1/20$. Thus $M(d) \ge q$, and scaling a maximum fractional subgraph down to mass $q$ completes the proof.
\end{proof}

Interchanging colour names if necessary, suppose that red has positive mass and satisfies $E_R/\Delta_R \ge T$. Then red itself can supply a long interval of integrated mass $E_R$ proportionally to~$y$. If $E_R \ge 9/20$, scaling red down supplies the entire demand on $[0,T]$. Otherwise $E_R < 9/20$, so $E_B = 1/2 - E_R > 1/20$, and Lemma~\ref{lem:cap} applied to blue supplies the remaining short-interval mass $q = 9/20 - E_R = E_B - 1/20$. By symmetry, the analogous blue case is also solved.

\subsection{Excluding simultaneous failure}
\label{subsec:simultaneous}

It remains to handle the balanced regime where $E_c < T\Delta_c \le T$ for both colours. Without loss of generality, write $e = E_B \le E_R = 1/2 - e$. Since $E_R < T$, we have $1/2 - T < e \le 1/4$.

Notice first how much each colour can supply on a short interval simply by scaling its full edge set:
\begin{itemize}
  \item \emph{Red on the short interval:} since $E_R \ge 1/4$, we have $3\sqrt{E_R/2} \ge 3/(2\sqrt{2}) > 1 \ge \Delta_R$, so red can supply its entire capacity $E_R$ on the short interval.
  \item \emph{Blue on the short interval:} scaling all blue capacities by $s/e \le 1$ gives mass $s$ and normalised maximum degree at most $(s/e)\Delta_B \le s/e$, which meets the short-interval requirement $s/e \le 3\sqrt{s/2}$ whenever $s \le 9e^2/2$. Thus blue can supply at least $s(e) := \min(e, 9e^2/2)$.
\end{itemize}
In both cases the supplied short mass is less than $T < 9/20$.

Now consider the long interval. By duality, a colour can supply long-interval mass $l$ if and only if $M(l/T) \ge l$, meaning $(l/T)w + K \ge l$, or equivalently $l(1-w/T) \le K$, for every half-integral price assignment of mean~$w$. This inequality is automatic for $w \ge T$, so the maximum feasible long mass of colour~$c$ is $L_c = \min_{w < T} K/(1 - w/T)$.

For \emph{both} colour orders to fail, we must have $L_B < 9/20 - E_R = e - 1/20$ (red short, blue long) and $L_R < 9/20 - s(e)$ (blue short, red long). Writing $A_c = E_c - K_c$, there must therefore exist two half-integral price assignments $\pi_B, \pi_R$ of means $w_B, w_R < T$ satisfying
\begin{align}
  A_B &> D_B := 1/20 + (e - 1/20)\,w_B/T, \nonumber \\
  A_R &> D_R := 1/20 - e + s(e) + \bigl(9/20 - s(e)\bigr)\,w_R/T. \label{eq:failure}
\end{align}

To show that~\eqref{eq:failure} is impossible, we upper-bound linear combinations $\alpha A_R + \beta A_B$ solely in terms of the marginals of $\pi_R$ and $\pi_B$. Draw two classes $u, v$ independently from the class distribution $(p_j)$ and set $H_c = \min\bigl(1, \pi_c(u) + \pi_c(v)\bigr) = 1 - \bigl(1 - \pi_c(u) - \pi_c(v)\bigr)_+$. Because each unordered type $h$ has capacity $b_h = \frac{1}{2}\prob(\{u,v\}=h)$, we have
\[
  A_c = \sum_{h \in c} b_h H_c(h) = \tfrac{1}{2}\E\bigl[H_c\,\mathbf{1}_{\{u,v\}\in c}\bigr]
  \qquad\text{and}\qquad
  e = E_B = \tfrac{1}{2}\E\bigl[\mathbf{1}_{\{u,v\}\in B}\bigr].
\]
Since every pair $\{u,v\}$ is either red or blue, for any $\alpha, \beta \ge 0$ and $\eta \in \mathbb{R}$,
\begin{equation}
\label{eq:support}
  \alpha A_R + \beta A_B - \eta e
  = \tfrac{1}{2}\E\bigl[\alpha H_R\,\mathbf{1}_{\{u,v\}\in R} + (\beta H_B - \eta)\,\mathbf{1}_{\{u,v\}\in B}\bigr]
  \le \tfrac{1}{2}\E\max\{\alpha H_R, \beta H_B - \eta\}.
\end{equation}

The marginal law of each half-integral price $\pi_c$ is completely determined by the two tail probabilities $a_c = \prob(\pi_c = 1)$ and $h_c = \prob(\pi_c \ge 1/2)$, with mean $w_c = (a_c + h_c)/2$. Fix the second endpoint's prices $(\pi_R(v), \pi_B(v))$. Then $\alpha H_R$ and $\beta H_B - \eta$ are nondecreasing functions of $\pi_R(u)$ and $\pi_B(u)$, respectively, and their maximum is always nonnegative (since $\alpha H_R \ge 0$). For every threshold $t \ge 0$, the event $\{\max(\alpha H_R, \beta H_B - \eta) > t\}$ is the union of two upper tails, whose probability is maximised when those tails overlap as little as possible---namely, when $\pi_R(u)$ is assigned decreasingly and $\pi_B(u)$ increasingly along a common uniform coordinate $U_1 \in [0,1]$. Integrating over $t \ge 0$ proves this domination for $u$; applying the same argument independently to $v$ shows that this single \emph{opposite ordering} simultaneously upper-bounds~\eqref{eq:support} for every $\eta \in \mathbb{R}$. Moreover, increasing either marginal $(a_c, h_c)$ pointwise preserves or increases this upper bound.

\begin{lemma}[Integer interval check]
\label{lem:cert}
For every finite template and pair of half-integral price assignments as above, the two strict inequalities in~\eqref{eq:failure} cannot hold simultaneously when $1/2 - T < e \le 1/4$, $0 \le a_c \le h_c$, and $a_c + h_c < 2T$ ($c \in \{R,B\}$).
\end{lemma}

\begin{proof}
Two independent companion verifiers exhaust a finite cover of closed axis-aligned boxes containing this five-dimensional real domain $(e, a_R, h_R, a_B, h_B)$.

On a box with $e \in [l, u]$, let $\rho_c \le w_c/T$ ($0 \le \rho_c \le 1$) be downward-rounded rational lower bounds computed from the box's lower endpoints. Since $1 - \rho_R \ge 0$ and $s(e)$ is nondecreasing with $s(e) \le 1/4 < 9/20$, valid lower bounds for $D_B$ and $D_R$ across the entire box are
\[
  1/20 + (l - 1/20)\rho_B,
  \qquad
  1/20 - u + s(l) + \bigl(9/20 - s(l)\bigr)\rho_R.
\]
For the upper bound, place the box's upper endpoints for $(a_R, h_R)$ and $(a_B, h_B)$ in the opposite ordering on $[0,1]$. This partitions $[0,1]$ into at most five subintervals on which $(\pi_R, \pi_B)$ is constant; for each pair of subintervals we take its exact area (capacity) and both clipped sums $H_R, H_B$. We test the five directions $(\alpha,\beta) \in \{(1,0),(0,1),(1,1),(2,1),(1,2)\}$. If for some direction the upper bound on $\alpha A_R + \beta A_B$ is at most the same linear combination of the lower bounds on $D_R$ and $D_B$, the entire box is certified infeasible and discarded; otherwise the box is bisected and both children are enqueued.

The JavaScript verifier (\texttt{verify-joint-prices.mjs}) works in integer units of $10^{-6}$ using the lower bound $3.162277 < \sqrt{10}$. For each direction $(\alpha,\beta)$ it computes the exact optimal upper bound over $\eta$ in~\eqref{eq:support} greedily, assigning blue mass $e \in [l,u]$ to interval pairs in order of decreasing gain $\beta H_B - \alpha H_R$ (splitting ties fractionally; the threshold gain serves as the supporting price~$\eta$). It may also tighten boxes using $A_c \le w_c$ (since $H_c \le \pi_c(u) + \pi_c(v)$), rounding $s(u)$ upward before subtracting in any lower bound for $9/20 - s(u)$. All integer products certifying exclusions lie within exact binary64 integer range, and every nonintegral quotient used in a floor or ceiling lies strictly further from a rounding boundary than its machine spacing.

The C\# verifier (\texttt{CheckTwoColours.cs}) is a completely independent implementation using $10^{-5}$ units, coordinates $(w_c, z_c)$ with $2z_c = \prob(\pi_c = 1/2)$ (so $a_c = w_c - z_c$, $h_c = w_c + z_c$), and checked 64-bit integer arithmetic. It tests~\eqref{eq:support} directly at all integer values of $2\eta \in \{-4,\dots,4\}$, taking $u$ for $\eta > 0$ and $l$ for $\eta < 0$ in $\eta e$. Both verifiers terminate with no uncovered boxes:
\begin{center}
\begin{tabular}{lrrr}\toprule
Verifier & Boxes visited & Leaf boxes & Maximum depth\\\midrule
\texttt{verify-joint-prices.mjs} & 2,745,429 & 1,372,715 & 36\\
\texttt{CheckTwoColours.cs} & 2,757,829 & 1,378,915 & 36\\\bottomrule
\end{tabular}
\end{center}
Because the input covers the full real parameter domain with rational box boundaries, this proves Lemma~\ref{lem:cert}.
\end{proof}

Combining Lemma~\ref{lem:cap} and Lemma~\ref{lem:cert}, every finite template admits a feasible measurable allocation on $[0,T]$.

\subsection{From fractional loads to ladder chains}
\label{subsec:transfer}

Set $m = 3t - 2$ and $C = \sqrt{10}$. Fix $C_1 > C$, let $N = \lceil C_1 t \rceil$, and fix an arbitrary red--blue colouring of $K_N$. Treat the $N$ vertices as template classes of mass $p_j = 1/N$, assigning arbitrary colours to the diagonal pairs. Let $\{v(y) : y \in [0, 1/C]\}$ be a feasible allocation from Sections~\ref{subsec:template}--\ref{subsec:simultaneous}.

To match the link index scale $[0,1]$, sample $X \sim \mathrm{Unif}[0,1]$ and define the rescaled random allocation $V_h(X) := C\,v_h(X/C)$. Because $dX = C\,dy$, each sample $V(X)$ is supported on a single colour and satisfies:
\begin{itemize}
  \item total mass $\sum_h V_h(X) = C\cdot(X/C) = X$;
  \item vertex incidence at every vertex $j$ at most $C p_j = C/N$;
  \item unconditional mean mass on every unordered pair $h$:
  \[
    \E[V_h(X)] = \int_0^1 C\,v_h(x/C)\,dx = C^2 \int_0^{1/C} v_h(y)\,dy \le \frac{C^2}{9}\,b_h \le \frac{(C/N)^2}{9},
  \]
  using~\eqref{eq:feas} and $b_{ij} = 1/N^2$ (for a diagonal, $b_{jj} = 1/(2N^2)$ satisfies the same upper bound).
\end{itemize}

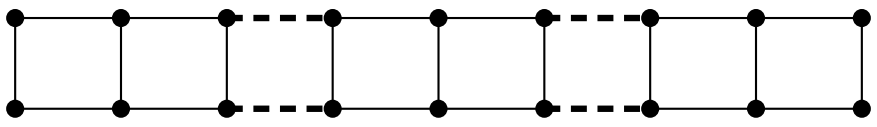
\begin{figure}[htbp]
\centering
\begin{tikzpicture}[x=7mm,y=6mm]
\foreach \i in {0,...,8}{\draw (\i,0)--(\i,1);}
\foreach \i in {0,1,3,4,6,7}{\foreach \j in {0,1}{\draw (\i,\j)--++(1,0);}}
\foreach \i in {2,5}{\foreach \j in {0,1}{\draw[densely dashed,very thick] (\i,\j)--++(1,0);}}
\foreach \i in {0,...,8}{\foreach \j in {0,1}{\fill (\i,\j) circle (1.7pt);}}
\end{tikzpicture}
\caption{Edge ordering of $L_9$ with block length $B=3$. Each block contributes $3B-2=7$ internal edges. The four dashed bridge rail edges come last; the corresponding four terminal prefixes are reserved before the internal prefixes are packed.}
\label{fig:ladder-order}
\end{figure}

\paragraph{Step 1: Ordering the ladder and reserving bridge links.}
Partition the $t$ columns of $L_t$ into consecutive blocks of fixed length~$B$ (with a possible shorter final block). Order $E(L_t)$ by taking all internal edges within blocks first (one block at a time), followed by the $2(\lceil t/B \rceil - 1)$ \emph{bridge} rail edges joining consecutive blocks (Figure~\ref{fig:ladder-order}).

We reserve the last $2(\lceil t/B \rceil - 1)$ prefixes (those involving bridge edges) first, in descending order. Since each reserved link is a subgraph of $L_t$ (so $\Delta \le 3$), the maximum degree removed during this entire stage is at most $3 \cdot 2(\lceil t/B \rceil - 1) = 6t/B + O(1)$. For sufficiently large $B$ (and large $t$), the residual host graph therefore retains relative minimum degree strictly above $3/4$ by a fixed margin.

At each bridge step, apply the two-colour degree form of Szemer\'edi's regularity lemma~\cite[Theorem~3.2]{bkll} with small density cutoff and $k$ clusters. Summing retained degrees across each cluster shows that the reduced graph still has minimum degree above $3k/4$. Keeping one dense regular colour on each retained pair, the long-cycle theorem~\cite[Theorem~2.2]{bkll} provides a monochromatic path on at least $2k/3 - O(1)$ clusters.

To embed a spanning monochromatic ladder into an even subpath $V_1, V_2, \dots, V_{2b}$ of this cluster path, delete vertices of low degree towards either path neighbour (costing a small fraction per cluster by regularity) and trim all clusters to a common \emph{even} size $M$, making every consecutive pair $(V_r, V_{r+1})$ super-regular. Now index the vertices $(r, c)$ of the ladder $L_{bM-1}$ by their \emph{level} $\ell = r + c \in \{0, 1, \dots, bM-1\}$; each level contains at most two vertices, and every edge of $L_{bM-1}$ connects adjacent levels. For each pair $(V_{2j-1}, V_{2j})$ ($1 \le j \le b$), assign the $M$ consecutive levels $(j-1)M, \dots, jM-1$ alternately, placing even levels in $V_{2j-1}$ and odd levels in $V_{2j}$. Each cluster receives at most $(M/2)\cdot 2 = M$ vertices, and because $M$ is even, the boundary edges from level $jM-1$ (odd, in $V_{2j}$) to level $jM$ (even, in $V_{2j+1}$) also run between consecutive path clusters. Padding with isolated vertices and applying the arrangeable blow-up lemma~\cite[Theorem~4]{bktw} (whose regularity tolerance depends only on the density, the reduced maximum degree~$2$, and the bounded arrangeability of $L_{bM-1}$, independently of~$k$) yields a monochromatic copy of $L_{bM-1}$. Choosing the regularity cutoffs small enough gives $bM - 1 \ge (1/3 - \eta)N > t$ rungs for any fixed $0 < \eta < 1/3 - 1/C_1$. Retaining just the required prefix reserves the bridge link.

\paragraph{Step 2: Projecting the fractional sample onto a regular partition.}
We fix the asymptotic parameters in the order $\lambda \to \sigma \to \delta \to B \to k_0, \gamma \to \epsilon \to t$. Specifically, put $\lambda = C_1/C > 1$, choose $1 < \sigma < \lambda$, and choose $\delta > 0$ small enough that
\[
  \sigma(1 - 4\delta) > 1
  \qquad\text{and}\qquad
  \frac{\sigma}{1 - 4\delta} < \lambda^2.
\]
In the residual host after all bridge links have been reserved, take a fresh simultaneous regular partition with equal cluster size $M$, $k_0 \le k \le K$ clusters, and an exceptional set. For each cluster pair and each colour $c \in \{R,B\}$, retain the pair-colour type $h$ if the cleaned bipartite subgraph of colour~$c$ is $\epsilon$-regular with density $p_h \ge \gamma$ (a cluster pair may retain both colours). Mark as \emph{bad} all reserved edges, edges deleted by the degree form, diagonals, edges inside clusters, edges incident to exceptional vertices, and edges of any colour below cutoff~$\gamma$. The total number of bad host pairs is $O\bigl((B^{-1} + k_0^{-1} + \epsilon + \gamma)N^2 + N\bigr)$, so the expected mass of $V(X)$ falling on bad pairs is at most $\delta^2$ once $B, k_0$ are sufficiently large and $\gamma, \epsilon$ are sufficiently small (with $\epsilon$ chosen after $B, \gamma$, independently of~$K$).

Condition on the event $\mathcal{E}$ that $X \ge 3\delta$ and the bad mass of $V(X)$ is at most~$\delta$. By Markov's inequality and $X \sim \mathrm{Unif}[0,1]$, we have $P := \prob(\mathcal{E}) \ge 1 - 4\delta$. Conditioned on $\mathcal{E}$, delete the bad mass and let $Z_h$ be the sum of $V_e(X)$ over all retained host edges $e$ in pair-colour type~$h$. Then:
\begin{itemize}
  \item $Z = (Z_h)$ is supported on a single colour, and every cluster $a$ has total incidence $\sum_{h \ni a} Z_h \le M \cdot (C/N) = CM/N$;
  \item on each retained pair-colour type $h$ of density $p_h \ge \gamma$ (containing $p_h M^2$ host edges), the conditional mean satisfies
  \[
    \E[Z_h \mid \mathcal{E}] \le \frac{1}{P}\,\E[Z_h] \le \frac{p_h M^2 (C/N)^2}{9P};
  \]
  \item conditioned on $\mathcal{E}$, $X$ is supported on $[3\delta, 1]$ with density at most $1/P$, so its conditional distribution function $U := F_{X\mid\mathcal{E}}(X)$ is uniform on $[0,1]$ and satisfies $X \ge 3\delta + PU$. Since at most $\delta$ bad mass was deleted, $\sum_h Z_h \ge X - \delta \ge 2\delta + PU$, whence $\sigma(1-4\delta) > 1$ gives
  \begin{equation}
  \label{eq:surplus}
    \sigma \sum_h Z_h \ge \sigma(2\delta + PU) \ge 2\delta + U.
  \end{equation}
\end{itemize}

For each internal prefix $i$, draw an independent copy $Z^{(i)}$ of $Z$ conditioned on $(i-1)/m \le U \le i/m$, and request $q_{ih} := \lfloor \sigma t Z^{(i)}_h / B \rfloor$ disjoint copies of $L_B$ on type~$h$. Let $J_i = \sum_h q_{ih}$ be the total number of blocks requested for link~$i$, and let $Q_i = \lceil i/(3B-2) \rceil = i/(3B-2) + O(1)$ be the number of $L_B$-blocks intersecting prefix~$i$.

This request profile meets every link's demand while leaving strict margins on both vertex and edge capacities:
\begin{enumerate}
  \item \emph{Block surplus (and uniform scale $J_i = \Theta(t)$).} By~\eqref{eq:surplus}, on $U \ge (i-1)/m$ we have
  \[
    J_i \ge \frac{t}{B}\Bigl(2\delta + \frac{i-1}{m}\Bigr) - O(K^2)
        \ge \frac{2\delta t}{B} + \frac{i}{3B} - O(K^2).
  \]
  The discrepancy $i/(3B-2) - i/(3B) = O(t/B^2)$ is smaller than $\delta t/B$ once $B$ is chosen large relative to $\delta^{-1}$. Hence, for all sufficiently large~$t$, $J_i \ge Q_i + \delta t/B$ uniformly for every internal link~$i$. Crucially, the term $2\delta$ in~\eqref{eq:surplus} also guarantees $J_i = \Theta(t)$ uniformly even for small $i$ (such as $i=1$).
  \item \emph{Vertex margin.} At any fixed link $i$ and cluster $a$, each side-respecting copy of $L_B$ uses $B$ vertices in~$a$. The total number of vertices requested in $a$ for link~$i$ is therefore
  \[
    \sum_{h \ni a} B q_{ih} \le \sigma t \sum_{h \ni a} Z^{(i)}_h \le \sigma t \cdot \frac{CM}{N} = \Bigl(\frac{\sigma}{\lambda} + o(1)\Bigr)M,
  \]
  which stays strictly below $M$ by a fixed relative margin since $\sigma < \lambda$.
  \item \emph{Edge margin (where the factor~$9$ cancels).} Since the intervals $[(i-1)/m, i/m]$ partition $[0,1]$ into $m$ equal parts, the law of total expectation gives $\sum_i \E[Z^{(i)}_h] \le m\,\E[Z_h \mid \mathcal{E}]$. By independence across~$i$, boundedness ($0 \le Z^{(i)}_h \le 1$), Chebyshev's inequality, and a union bound over the bounded number $O(K^2)$ of types~$h$, there is an outcome with $\sum_i Z^{(i)}_h \le m\,\E[Z_h \mid \mathcal{E}] + o(t)$ simultaneously for all~$h$. Each block $L_B$ uses $3B-2 < 3B$ edges, so the total edge count requested on type~$h$ across all $m < 3t$ internal links is at most
  \[
    \sum_i (3B-2) q_{ih}
    \le 3\sigma t \sum_i Z^{(i)}_h
    \le 3\sigma t \cdot 3t \cdot \frac{p_h M^2 (C/N)^2}{9P} + o(t^2)
    = \Bigl(\frac{\sigma}{P\lambda^2} + o(1)\Bigr) p_h M^2.
  \]
  Here the $3t$ links and the $3B$ edges per $L_B$-block (divided by~$B$) multiply to~$9$, cancelling the $1/9$ from~\eqref{eq:feas}. Because $\sigma/(P\lambda^2) \le \sigma/((1-4\delta)\lambda^2) < 1$, every edge capacity also has a fixed positive relative margin.
\end{enumerate}

\paragraph{Step 3: Distributions on $L_B$-copies with bounded marginals.}
Write $b = 3B - 2$. We claim that for any prescribed $\xi > 0$, once $\epsilon$ is sufficiently small and $M$ sufficiently large, each retained $\epsilon$-regular pair of density $p \ge \gamma$ supports a probability distribution on side-respecting copies of $L_B$ such that:
\begin{itemize}
  \item every vertex is used with probability at most $(1+\xi)B/M$;
  \item every present edge is used with probability at most $(1+\xi)b/(pM^2)$; and
  \item every set of $j \le 2B$ specified distinct vertices is used with probability $O_{B,\gamma}(M^{-j})$.
\end{itemize}
Indeed, $\epsilon$-regularity bounds the cut discrepancy from constant density $p$ by $\epsilon M^2$, so telescoping one edge at a time counts any fixed simple bipartite pattern $F$ with normalised homomorphism density $p^{e(F)} + O_F(\epsilon)$ (collisions cost $O_F(1/M)$). For a uniformly random labelled embedding of $L_B$, the normalised rooted extension count at a fixed vertex role has mean $p^b + o(1)$ and second moment $p^{2b} + o(1)$ (by gluing two copies at that vertex), and at a uniformly chosen present edge for a fixed edge role has limits $p^{b-1}$ and $p^{2b-2}$ (gluing on the edge and conditioning on its presence). Hence the fraction of exceptional roots whose extension count exceeds $(1+\xi/2)$ times the expectation tends to~$0$ as $\epsilon \to 0$ and $M \to \infty$. Deleting all embeddings that use an exceptional root removes an arbitrarily small fraction of all embeddings (using the crude $O_B(M^{2B-j})$ count through $j$ fixed vertices). Conditioning the uniform distribution on the surviving embeddings and summing the good-root bounds over the $B$ vertex roles per side and $b$ edge roles yields the asserted marginals. Choose $\xi$ strictly inside both resource margins before fixing~$\epsilon$.

\paragraph{Step 4: Packing all internal links via a pseudorandom hypergraph matching.}
Construct a weighted $(5B-2)$-uniform hypergraph $\mathcal{H}$ whose vertex set consists of two kinds of elements: (i) host edges, and (ii) ordered link--vertex pairs $(i, v)$ where $i$ is an internal link index and $v \in V(K_N)$. Each side-respecting copy of $L_B$ drawn for $(i, h)$ defines a hyperedge of size $b + 2B = 5B - 2$ consisting of its $b$ host edges and its $2B$ pairs $(i, v)$; assign it weight $q_{ih}$ times its probability under the Step~3 distribution (combining identical images). A matching in $\mathcal{H}$ automatically guarantees that copies assigned to the same link $i$ are \emph{vertex-disjoint} (so they assemble into a disjoint union of $L_B$-blocks) and that all copies across all links are \emph{pairwise edge-disjoint}.

By the vertex and edge capacity margins together with the marginal bounds from Step~3, every vertex of $\mathcal{H}$ has total incident weight at most $1 - \zeta$ for a fixed constant $\zeta > 0$. Moreover, every pair of distinct vertices of $\mathcal{H}$ has common weight (codegree) $O(1/t)$:
\begin{itemize}
  \item two host edges span at least $3$ host vertices, appearing with probability $O(M^{-3}) = O(t^{-3})$ among $\sum_i q_{ih} = O(t^2)$ requests;
  \item two pairs $(i, u), (i, v)$ with the same link index $i$ specify $2$ host vertices among $O(t)$ requests for link~$i$, contributing $O(t \cdot M^{-2}) = O(1/t)$;
  \item a host edge and a pair $(i, v)$ specify at least $2$ host vertices within link~$i$, again contributing $O(1/t)$;
  \item two pairs with different link indices have codegree~$0$.
\end{itemize}
Each individual hyperedge has weight $O(t \cdot M^{-2B}) = O(t^{1-2B})$, and the total weight of hyperedges tagged with link~$i$ is $J_i = \Theta(t)$ uniformly in~$i$.

Set $D = \lfloor \sqrt{t} \rfloor$ and form an unweighted random subhypergraph $\mathcal{H}'$ by independently retaining each hyperedge of weight~$w$ with probability $Dw \le 1$. The vertex degrees, codegrees, and link-$i$ edge counts in $\mathcal{H}'$ are sums of independent Bernoulli variables with means at most $(1-\zeta)D$, $O(D/t) = O(t^{-1/2})$, and $D J_i = \Theta(t^{3/2})$, respectively. By Chernoff's inequality and a union bound over the polynomially many events, with high probability $\mathcal{H}'$ simultaneously satisfies $\Delta(\mathcal{H}') \le D$, maximum codegree $\Delta_2(\mathcal{H}') \le D^{1/2}$, and $(1+o(1))D J_i$ hyperedges of each link tag~$i$.

Apply the pseudorandom hypergraph matching theorem~\cite[Theorem~1.2]{egj} to $\mathcal{H}'$ (with codegree exponent~$1/2$) and the indicator weight functions of the link tags~$i$. There are polynomially many edges and indicators, and each indicator has total weight $\Theta(D J_i) = \Theta(Dt) \gg D^{3/2}$. The theorem therefore produces a matching in $\mathcal{H}'$ containing $(1+o(1))J_i$ blocks for every internal link~$i$. Since $J_i \ge Q_i + \delta t/B$, this leaves at least $Q_i$ disjoint $L_B$-blocks for every internal link~$i$ once $t$ is sufficiently large. Trimming each link's blocks to the prescribed prefix of $L_t$ and combining them with the reserved bridge links from Step~1 realises a Ramsey chain with target $L_t$ in every red--blue colouring of $K_N$. Letting $C_1 \downarrow \sqrt{10}$ completes the proof of Theorem~\ref{thm:ladder}.

\section{Prescribed Profiles for Matching Extensions}
\label{sec:matching-profiles}

Write $G_q=F\sqcup M_q$, with $h=v(F)$, $e=e(F)$, $\tau=\tau(F)$ and $\chi=\chi(F)$. The position of the last edge of $F$ determines how many subsequent links must contain a copy of the entire core. If the matching comes first, only the last $e$ links need any core edges. We reserve these links backwards and use the edges left over to pack the matching chain. If the core comes first, all $q+1$ links from size $e$ onwards contain $F$. Colouring between $\chi-1$ parts red forces every such link into blue. The proof of the upper bound must accommodate every interleaving of the two edge sets.

\subsection{Proof of Theorem~\ref{thm:matching-exact}}

\paragraph{Lower bound.}
On $3q + h + \tau - 2$ vertices, colour all edges inside a subset $A$ of size $2q + h - 1$ red, and colour all remaining edges blue. The red graph has only $2q + h - 1 < v(G_q)$ non-isolated vertices, so it contains no copy of $G_q$. Every blue edge meets the complement $B$ of size $q + \tau - 1$, whereas $\tau(G_q) = q + \tau$, so the blue graph also avoids $G_q$. Hence $\R(G_q) \ge 3q + h + \tau - 1$.

\paragraph{Matching-profile tool.}
We use a minimum-degree Ramsey theorem for matchings due to Omidi, Raeisi, and Rahimi~\cite[Corollary~1.4]{OmidiRaeisiRahimi2017}: every red--blue colouring of a graph on at least $3j-1$ vertices with minimum degree at least $2j-1$ contains a monochromatic $M_j$. Deleting the edges of this $M_j$ lowers each vertex degree by at most~$1$, preserving the hypotheses for $j-1$. Iterating downward therefore forces the entire matching profile $(M_1,\dots,M_j)$.

\paragraph{The $F$-tie lemma.}
To place the final $e$ links $F_i \sqcup M_q$ ($i = e, \dots, 1$) edge-disjointly without raising the vertex count above $3q + h + \tau - 1$, we need a degree-robust version of the classical Burr--Erd\H{o}s--Spencer~\cite{BurrErdosSpencer1975} / Buci\'c--Sudakov~\cite{BucicSudakov2023} argument.

\begin{lemma}
\label{lem:tie}
Let $H$ be a graph of order $3q + h + \tau - 1$ whose missing edges have maximum degree at most~$d$. Every red--blue colouring of $H$ contains a monochromatic copy of $F \sqcup M_q$ whenever
\[
  S = 2 + (2h-1)d + h\,2^{2h-1} \qquad\text{and}\qquad q \ge (d+1)S.
\]
\end{lemma}

\begin{proof}
Suppose first that each colour contains a clique of order~$S$. The two cliques share at most one vertex (any two shared vertices would have an edge of both colours), so deleting that vertex if present leaves vertex-disjoint red and blue cliques of order $S-1$. Pick $2h-1$ vertices from the first clique and discard their at most $(2h-1)d$ non-neighbours in the second. The remaining $(S-1)-(2h-1)d = 1 + h\,2^{2h-1}$ vertices each have a binary colour vector of length $2h-1$ towards the selected $2h-1$ vertices. By the pigeonhole principle, at least $h$ of them share the same colour vector, and at least $h$ coordinates of that vector have the same colour. This yields two disjoint cliques of order $h$ of opposite colours with all $h^2$ crossing edges monochromatic---say, red.

From these two cliques we build a classical \emph{$F$-tie}: place a blue copy of $F$ inside the blue $K_h$, and place a red copy of $F$ by putting a minimum vertex cover (of size~$\tau$) in the red $K_h$ and the remaining $h-\tau$ independent vertices inside the blue $K_h$ (reusing vertices of the blue $F$). All required red edges are available because the crossing edges are red, and the union uses only $h+\tau$ vertices while offering a copy of $F$ in \emph{whichever} colour we later need. On the remaining $3q-1$ vertices, the induced minimum degree is at least $3q - 2 - d \ge 2q - 1$ (since $q \ge d+1$). By~\cite[Corollary~1.4]{OmidiRaeisiRahimi2017}, those $3q-1$ vertices contain a monochromatic $M_q$, which pairs with the copy of $F$ of its colour in the $F$-tie.

Now suppose that at most one colour contains $K_S$. If one colour has $K_S$, choose a copy of $F$ in that colour. If neither does, greedy colouring of the missing graph (of maximum degree at most~$d$) finds a clique in $H$ of order at least $\lceil(3q+h+\tau-1)/(d+1)\rceil > 3S > \binom{2h-2}{h-1} \ge \R(K_h)$, which yields a monochromatic $F$. In either case, call the colour of this copy of $F$ blue; then red contains no $K_S$. Delete the $h$ vertices of this blue $F$ and take a maximal blue matching $M$ on the remaining $3q + \tau - 1$ vertices. Every edge of $H$ inside the uncovered set $U$ is red. Greedy colouring of the missing graph partitions $U$ into at most $d+1$ cliques of $H$ (hence red cliques), each of size at most $S-1$, so $|U| \le (d+1)(S-1)$. Thus $M$ has at least
\[
  \frac{3q + \tau - 1 - (d+1)(S-1)}{2} \ge q
\]
edges (using $q \ge (d+1)S$ and $\tau \ge 1$), giving a blue $F \sqcup M_q$.
\end{proof}

\begin{proof}[Proof of Theorem~\ref{thm:matching-exact}]
Order the edges of $F$ arbitrarily and let $F_i$ be the subgraph formed by the first $i$ edges, with isolated vertices suppressed. Starting from $K_{3q+h+\tau-1}$, reserve monochromatic copies of $F_i \sqcup M_q$ in descending order $i = e, e-1, \dots, 1$. Each reserved link has maximum degree at most $\Delta(F)$, so the union of all previously reserved links always has maximum degree at most $d := e\Delta(F)$, independent of~$q$. Since $v(F_i) \le h$ and $\tau(F_i) \le \tau$, we may apply Lemma~\ref{lem:tie} to an induced subhost on $3q + v(F_i) + \tau(F_i) - 1$ vertices using the uniform parameter $S = S(h,d)$ whenever $q \ge (d+1)S$.

After reserving all $e$ links $F_e \sqcup M_q, \dots, F_1 \sqcup M_q$, pick any $3q-1$ vertices of the host. Their residual minimum degree is at least $3q - 2 - d \ge 2q - 1$, so~\cite[Corollary~1.4]{OmidiRaeisiRahimi2017} supplies the remaining matching links $M_q, M_{q-1}, \dots, M_1$. Reading all links in increasing order yields a Ramsey chain realising the prescribed matching-first profile~$P$. Thus $\TR(P) \le 3q + h + \tau - 1$, which together with $\R(G_q) \ge 3q + h + \tau - 1$ and~\eqref{eq:basic-chain} proves Theorem~\ref{thm:matching-exact}.
\end{proof}

\paragraph{Uniform onset.}
For every $h \ge 3$, the least $q_0(h)$ such that Theorem~\ref{thm:matching-exact} holds for all $h$-vertex targets $F$ and all $q \ge q_0(h)$ satisfies $q_0(h) = 2^{\Theta(h)}$. Indeed, $d = e\Delta(F) = O(h^3)$ in Lemma~\ref{lem:tie} gives $q_0(h) = O(h^4 4^h + h^7)$, whereas taking $F = K_h$ requires $3q + 2h - 2 \ge \R(K_h) \ge \lfloor 2^{(h-1)/2} \rfloor$ (since the expected number of monochromatic $K_h$'s in a fair random colouring on $\lfloor 2^{(h-1)/2}\rfloor$ vertices is at most $2/h! < 1$ for $h \ge 3$). These estimates do not determine the exact onset for an individual core~$F$.

\subsection{Proof of Theorem~\ref{thm:profile-limit}}

\paragraph{Lower bound.}
Every terminal link contains $M_q$, so $\TR(P) \ge \R(M_q) = 3q - 1$ for every profile $P \to G_q$. For the second term, put $r = \chi - 1 \ge 1$ and partition $K_N$ into $r$ nearly equal parts (sizes $\lfloor N/r\rfloor$ or $\lceil N/r\rceil$), colouring edges inside parts blue and edges across parts red. The red graph is $r$-partite and therefore $F$-free. In any core-first profile $P$, all $q+1$ links of sizes $e, e+1, \dots, e+q$ contain~$F$ and must therefore be blue. Their total edge count is $(q+1)e + q(q+1)/2 = (q+1)(q+2e)/2$. Meanwhile, every vertex has blue degree at most $\lceil N/r \rceil - 1 = \lfloor (N-1)/r \rfloor < N/r$, so the blue graph has fewer than $N^2/(2r)$ edges. Consequently $\TR(P)^2 \ge r(q+1)(q+2e)$, which together with $3q-1$ gives $\liminf_{q\to\infty} \max_{P\to G_q} \TR(P)/q \ge \max\{3,\sqrt{r}\} = c$.

\paragraph{Upper bound: setup and case split.}
Fix $\varepsilon > 0$, write $Q = q + e$, and set $N = \lceil (c+\varepsilon)Q \rceil$. Suppose for contradiction that for infinitely many $q$ there exist a red--blue colouring of $K_N$ and a prescribed profile $P \to G_q$ that fails to appear. Passing to a subsequence, we may assume that the normalised copy counts of red and blue $F$'s (each divided by $N^h$) converge. By double counting over $\R(F)$-subsets---each of which contains a monochromatic $F$---the sum of the two limits is strictly positive, so at least one colour is \emph{abundant} (has $\Omega(N^h)$ copies of $F$). We prove that every sufficiently large colouring in this subsequence supports \emph{every} prescribed profile $P \to G_q$, giving a contradiction.

Write the $i$-th link of $P$ ($1 \le i \le Q$) as $F'_i \sqcup M_{a_i}$ using a single nested representation inside $G_q$, with $F'_i \subseteq F$ and $a_i \le i$. The strategy splits cleanly according to whether both colours are abundant or one colour is scarce.

\paragraph{Step 1: Reserving $F$ in a tiny set $W$ (and the two-abundant-colours case).}
We first find a single set $W \subseteq V(K_N)$ of size $o(N)$ supporting $Q$ pairwise edge-disjoint copies of $F$ in \emph{each} abundant colour. Sample vertices independently into $W$ with probability $p = N^{-1/3}$, so $|W| = (1+o(1))N^{2/3} = o(N)$ with high probability. For each abundant colour, the expected number of copies of $F$ inside $W$ is $\Omega((Np)^h)$. Pairs of copies sharing $j \ge 1$ vertices contribute $O((Np)^{2h-j})$ to the variance (disjoint pairs have zero covariance), so by Chebyshev's inequality both abundant colours simultaneously have $\Omega(|W|^h)$ copies inside $W$ with high probability. Greedily choosing a copy and discarding all copies sharing an edge rules out at most $O(|W|^{h-2})$ copies per step, yielding $\Omega(|W|^2) = \Omega(N^{4/3}) \gg Q$ pairwise edge-disjoint copies of $F$ per abundant colour.

If \emph{both} colours are abundant, we are done immediately: outside $W$ there remain $N - |W| = (c+\varepsilon-o(1))Q \ge 3Q - 1$ vertices, so~\cite[Corollary~1.4]{OmidiRaeisiRahimi2017} packs the full matching profile $(M_1,\dots,M_Q)$ outside~$W$. For each $i \in \{1,\dots,Q\}$, trim $M_i$ to $a_i$ edges and pair it with a fresh reserved copy of $F$ of the same colour inside $W$ (restricted to $F'_i$), noting that the vertex-disjointness of $W$ and $V(K_N)\setminus W$ guarantees a true disjoint union $F'_i \sqcup M_{a_i}$ (including when either part is empty).

\paragraph{Step 2: One scarce colour and hereditary blue density.}
Assume now that red has $o(N^h)$ copies of $F$, so only blue is abundant. We will pack all $Q$ matchings purely in blue outside~$W$, then attach the reserved blue copies of $F'_i$ from~$W$.

Let $H$ be the blue graph on $V(K_N)\setminus W$ (or any vertex-deleted restriction of it). We claim that uniformly over all subsets $A \subseteq V(H)$,
\[
  e_H(A) \ge \frac{|A|^2}{2r} - o(N^2),
\]
including when $\chi = 2$ ($r=1$). Indeed, if some subset $A$ violated this by $\delta N^2$ (forcing $|A| = \Omega(N)$), then red would have edge density at least $1 - 1/r + \delta'$ on $A$; by the Erd\H{o}s--Simonovits supersaturation theorem~\cite{ErdosSimonovits1983}, $A$ would contain $\Omega(|A|^h) = \Omega(N^h)$ red copies of $F$, contradicting scarcity of red. Since $c \ge \sqrt{r}$, we may replace $1/r$ by $1/c^2$. Sampling a random subset $A$ by including each vertex $v$ independently with probability $w_v \in [0,1]$ and using $\E[|A|^2] = (\E|A|)^2 + \operatorname{Var}(|A|) \ge (\sum_v w_v)^2$ yields the uniform weighted density bound
\begin{equation}
\label{eq:weighted-blue}
  \sum_{uv \in E(H)} w_u w_v \ge \frac{\bigl(\sum_v w_v\bigr)^2}{2c^2} - o(N^2)
  \qquad \text{for all } w_v \in [0,1].
\end{equation}

\paragraph{Step 3: Packing long blue matchings via fractional duality and Vizing's theorem.}
Put $L = \lfloor (N - |W|)/c \rfloor$ and restrict $H$ to $\lfloor cL \rfloor$ vertices outside~$W$; note that $L/Q \to 1 + \varepsilon/c > 1$. Set $k = \lceil L/2 \rceil$ and $b = k - 1$. We claim that $H$ contains a spanning subgraph of maximum degree at most $b$ with at least $L^2/2 - o(L^2)$ edges.

Consider the fractional relaxation in which each edge of $H$ has a variable in $[0,1]$ and each vertex has capacity~$b$. By linear programming duality, its optimum is
\[
  \min_{0 \le y_v \le 1} \left\{ b \sum_v y_v + \sum_{uv \in E(H)} (1 - y_u - y_v)_+ \right\},
\]
where $y_v \le 1$ follows by truncation. By the exact same extreme-point argument as in Section~\ref{subsec:template}, a minimiser takes values in $\{0, 1/2, 1\}$. Let $S, T, U$ be the sets of vertices priced $1, 1/2, 0$, respectively, and write $s = |S|/L$, $t = |T|/L$, so $|U|/L = c - s - t + O(1/L)$. The dual edge term is $e_H(U) + e_H(U,T)/2$. For any $a \in [0, 1/2]$, assign weights $1$ on $U$, $a$ on $T$, and $0$ on $S$ in~\eqref{eq:weighted-blue}; since $a \le 1/2$ and $e_H(T) \le |T|^2/2$,
\[
  e_H(U) + \tfrac{1}{2}e_H(U,T)
  \ge \sum_{uv\in E(H)} w_u w_v - a^2 e_H(T)
  \ge \frac{(|U| + a|T|)^2}{2c^2} - \frac{a^2|T|^2}{2} - o(L^2).
\]
Dividing the dual objective by $L^2/2$ (and using $b = L/2 + O(1)$) gives a lower bound of
\[
  \Phi_a(s,t) - o(1), \qquad \Phi_a(s,t) := s + \frac{t}{2} + \frac{(c - s - t + at)^2}{c^2} - a^2 t^2.
\]
For every fixed $a \in [0,1/2]$, we have $\partial_s \Phi_a = 1 - 2(c - s - t + at)/c^2 \ge 1 - 2/c > 0$ (as $c \ge 3$), so $\Phi_a$ is minimised at $s = 0$.
\begin{itemize}
  \item If $c \ge 4$, setting $a = 0$ gives $\Phi_0(0,t) = 1 + (1/2 - 2/c)t + t^2/c^2 \ge 1$.
  \item If $3 \le c \le 4$, set $t_0 = 2c/(c^2+1)$. For $t_0 \le t \le c$, choosing $a = (c-t)/((c^2-1)t) \in [0,1/2]$ simplifies the lower bound to
  \[
    \frac{t}{2} + \frac{(c-t)^2}{c^2-1}
    \ge \frac{c}{2} - \frac{c^2-1}{16}
    = 1 + \frac{(c-3)(5-c)}{16} \ge 1.
  \]
  For $0 \le t \le t_0$, setting $a = 1/2$ yields a concave quadratic in~$t$ that equals $1$ at $t=0$ and coincides with the preceding branch ($\ge 1$) at $t = t_0$, hence is at least~$1$ on $[0, t_0]$.
\end{itemize}
Thus the fractional optimum is at least $L^2/2 - o(L^2)$. At an optimal primal extreme point, at most $|V(H)|$ edge variables lie strictly in $(0,1)$ (otherwise their columns in the vertex--edge incidence matrix are linearly dependent, admitting a two-sided feasible perturbation). Rounding those $O(L)$ fractional variables down to~$0$ yields an integral subgraph $H' \subseteq H$ of maximum degree at most $b = k-1$ with at least $L^2/2 - o(L^2)$ edges.

By Vizing's theorem~\cite{Vizing1964}, $H'$ admits a proper $k$-edge-colouring. Repeatedly balancing any two colour classes whose sizes differ by at least~$2$ (swapping colours along an alternating path with one extra edge in the larger class strictly decreases the sum of squared sizes) produces $k$ edge-disjoint blue matchings whose sizes differ by at most~$1$. Each matching has size at least $(L^2/2 - o(L^2))/k - 1 = L - o(L) > Q + 1$ for sufficiently large~$q$.

Keep $\lceil Q/2 \rceil \le k$ of these matchings. For each $1 \le i < Q + 1 - i$, split one matching into two disjoint matchings of sizes $i$ and $Q + 1 - i$; if $Q$ is odd, take size $(Q+1)/2$ from the remaining matching. This produces pairwise edge-disjoint blue matchings $M_1,\dots,M_Q$ outside~$W$. Trimming $M_i$ to $a_i$ edges and combining with fresh reserved blue copies of $F'_i$ inside~$W$ realises the prescribed profile~$P$ and completes the proof of Theorem~\ref{thm:profile-limit}.

\section{Connected Profiles with a Common Target}
\label{sec:connected-profiles}

The separation between profiles in Theorems~\ref{thm:matching-exact} and~\ref{thm:profile-limit} relied on the disconnected structure of $F \sqcup M_q$. A natural question is whether requiring every link of a prescribed profile to be \emph{connected} forces all profiles of a common target $G$ to have comparable thresholds. Theorem~\ref{thm:connected-profiles} shows that the answer is strongly negative.

\paragraph{Idea of the construction.}
To create a wide gap between two connected profiles $P, P' \to G$, we glue two components with contrasting roles at a single root vertex $x_1$:
\begin{enumerate}
  \item an \emph{edge-heavy bipartite backbone} $H$, built by chaining $q$ copies of $K_{d,d}$ along a path. Because $H$ has $e(H) \approx d^2 q$ edges on only $v(H) \approx 2dq$ vertices, its vertex count is an arbitrarily small fraction $O(1/d)$ of $m = e(G)$, making prefixes of $H$ effortless to embed greedily into any dense monochromatic graph on $(1+\eta)m$ vertices;
  \item a small clique $K_s$ attached at $x_1$, acting as a \emph{colour-forcing switch}.
\end{enumerate}
In the cheap profile $P$, we grow the entire backbone $H$ first and flip the $K_s$ switch only for the final $f = \binom{s}{2}$ links---which we can afford to place inside $f$ vertex-disjoint Ramsey subhosts using a linear bandwidth Ramsey theorem. In the expensive profile $P'$, we flip the $K_s$ switch \emph{first}, trapping almost all $m(m+1)/2$ edges of the chain inside the blue part of a balanced $(s-1)$-partite colouring.

\begin{proof}[Proof of Theorem~\ref{thm:connected-profiles}]
Fix an integer $s \ge 3$ and a real number $0 < \eta \le 1$, and write $f = \binom{s}{2}$. Let $H$ consist of $q \ge 2$ vertex-disjoint copies of $K_{d,d}$, with a distinguished root vertex $x_i$ in the $i$-th block, together with the path edges $x_i x_{i+1}$ for $1 \le i \le q-1$. Obtain the connected target graph $G$ by identifying one vertex of a copy of $K_s$ with $x_1$. Then
\[
  v := v(G) = 2dq + s - 1,
  \qquad
  m := e(G) = (d^2+1)q - 1 + f,
  \qquad
  \chi(G) = s,
\]
since $H$ is bipartite and $s \ge 3$. The maximum degree of $G$ is $d + s$ (attained at~$x_1$). Ordering the $s-1$ vertices of $K_s \setminus \{x_1\}$ first, followed by blocks $1, \dots, q$ consecutively with each root $x_i$ placed at the beginning of block~$i$, shows that $G$ has bandwidth at most $\max(2d, s-1)$. All parameters $s, \eta, d$ will be fixed before $q \to \infty$.

Define two connected ascending profiles $P, P' \to G$ as follows:
\begin{itemize}
  \item \emph{Profile $P$ (backbone first, clique last):} take a spanning tree of $H$ rooted at $x_1$ in a growing connected order, then add the remaining edges of $H$; finally, build $K_s$ by taking the $s-1$ edges incident to $x_1$ first, followed by the remaining $\binom{s-1}{2}$ edges of $K_s$.
  \item \emph{Profile $P'$ (clique first, backbone last):} build $K_s$ starting with the $s-1$ edges incident to $x_1$, then the remaining edges of $K_s$; finally, grow a spanning tree of $H$ from $x_1$ and add the remaining edges of $H$.
\end{itemize}
By construction, every prefix of both $P$ and $P'$ is connected.

\paragraph{Upper bound for $P$.}
Set $N = \lceil (1+\eta)m \rceil$. Because $G$ has chromatic number~$s$, bounded maximum degree, and bounded bandwidth ($= o(v)$ as $q \to \infty$), the small-bandwidth Ramsey theorem of Allen, Brightwell, and Skokan~\cite[Theorem~13]{AllenBrightwellSkokan2013} gives $\R(G) \le (2s+4)v$ for all sufficiently large $q$ (with the onset threshold depending on $d, s$, while the linear coefficient $2s+4$ depends only on~$s$). Since $v/m \to 2d/(d^2+1)$ as $q \to \infty$, we may choose $d \ge 2$ large enough (in terms of $s, \eta$) that $f(2s+4)v < N$ for all large~$q$. Partition $f(2s+4)v$ vertices of $K_N$ into $f$ vertex-disjoint complete subhosts of order $(2s+4)v$; in each subhost, take a monochromatic copy of $G$ and retain the required subgraph to reserve the last $f$ links of $P$ edge-disjointly.

To place each earlier link $i \in \{1, \dots, m-f\}$ (which is a subgraph of $H$), observe that at most $\sum_{j=1}^m j = m(m+1)/2$ host edges are ever reserved. Hence at every step, the currently denser colour has at least
\[
  \tfrac{1}{2}\Bigl[\binom{N}{2} - \frac{m(m+1)}{2}\Bigr]
  = \left(\frac{1 - (1+\eta)^{-2}}{4} + o(1)\right) N^2
\]
unreserved edges. Put $a := \bigl(1 - (1+\eta)^{-2}\bigr)/8 > 0$, so for large~$q$ the denser colour has strictly more than $aN^2$ unreserved edges. Iteratively deleting vertices of degree less than $aN$ removes fewer than $aN^2$ edges in total, leaving a nonempty monochromatic subgraph $J$ with minimum degree at least $aN$. Enlarge $d$ further (still depending only on $s, \eta$) so that $2dq < aN/2$ for all large~$q$; this is compatible with the previous choice since $2dq/N \to 2d/\bigl((1+\eta)(d^2+1)\bigr) \to 0$ as $d \to \infty$.

We now embed $H$ greedily into $J$ block by block, starting from an arbitrary root $x_1 \in V(J)$. At any stage of growing this single copy of $H$, removing all previously used vertices except the current root $x = x_i$ leaves a subgraph $J'$ of minimum degree at least $aN - 2dq > aN/2$. Count pairs $(z, D)$ where $z \in N_{J'}(x)$ and $D$ is a $(d-1)$-subset of $N_{J'}(z) \setminus \{x\}$. The number of such pairs is at least
\[
  (aN/2)\binom{\lfloor aN/2 \rfloor - 1}{d-1},
\]
whereas there are at most $\binom{N}{d-1}$ choices for $D$. Since $a, d$ are fixed and $N \to \infty$, by averaging some $(d-1)$-set $D$ occurs with at least $d$ distinct vertices $z_1, \dots, z_d \in N_{J'}(x)$. Because $J'$ has no loops, $\{z_1,\dots,z_d\}$ is disjoint from $D \cup \{x\}$, forming a copy of $K_{d,d}$ containing $x_i = x$. After placing block~$i$, deleting its other $2d-1$ vertices still leaves $x_i$ with at least $aN/2 - 2d > 0$ unused neighbours in $J'$; pick one as $x_{i+1}$ and repeat until all $q$ blocks of $H$ are placed. Retaining only the $i$-th prefix of $H$ and reserving its edges (future links may reuse any vertices of $K_N$) yields $\TR(P) \le \lceil (1+\eta)m \rceil$ for all sufficiently large~$q$.

\paragraph{Lower bound for $P'$.}
On $n$ vertices, partition $V(K_n)$ into $s-1$ nearly equal parts, colouring edges inside parts blue and edges across parts red. The red graph is $(s-1)$-partite and therefore $K_s$-free, so every link of $P'$ of size $f, f+1, \dots, m$ must be blue. As in the proof of Theorem~\ref{thm:profile-limit}, every vertex has blue degree less than $n/(s-1)$, so at most $n^2/[2(s-1)]$ blue edges are available, whereas these links require $\sum_{i=f}^m i = [m(m+1) - (f-1)f]/2$ edges. Thus
\[
  \TR(P')^2 \ge (s-1)\bigl[m(m+1) - (f-1)f\bigr].
\]
Letting $q \to \infty$ (so $m \to \infty$ with $f$ fixed) yields
\[
  \liminf_{q\to\infty} \frac{\TR(P')}{\TR(P)} \ge \frac{\sqrt{s-1}}{1+\eta}.
\]
Choosing $s$ large enough that $\sqrt{s-1}/(1+\eta) > A$ (for instance, $\eta = 1$ and $s > 4A^2 + 1$) produces arbitrarily large connected graphs $G$ of bounded degree $d+s$ and bounded bandwidth $\max(2d, s-1)$ with $\TR(P') > A\,\TR(P)$. Since $\TR(G) \le \TR(P)$, the same separation holds between $\TR(P')$ and the adaptive target Ramsey number $\TR(G)$.
\end{proof}

\section{Verification and Reproducibility}
\label{sec:repro}

Lean~4.19.0 checks the obstruction on nine vertices in Proposition~\ref{prop:bowtie-lower} and the finite lemma used for the upper bound. For Lemma~\ref{lem:host-T}, the kernel checks a decision tree with $3{,}938$ leaves, each exhibiting a monochromatic triangle with a two-edge tail. The degree calculation is also formalised under the packing hypotheses of Section~\ref{sec:degree}.

The archive~\cite{TargetRamseyV3} contains the certificates for the five-edge classification, both enumerators for the $3\times 3$ grid, and the $4{,}518$ critical colourings on eleven vertices. Its README gives the reproduction commands and tool versions.

The two interval verifiers for Lemma~\ref{lem:cert} are included in the \texttt{ladder} directory. Run \texttt{node verify-joint-prices.mjs} there, or compile \texttt{CheckTwoColours.cs} with checked integer arithmetic and run the executable. These programs verify the numerical exclusion in the ladder proof.

\paragraph{Acknowledgments.}
The author used AI tools to explore constructions, develop proofs and verification code, and draft, review, and edit the manuscript. The author is responsible for the proofs, code, and text.

\bibliographystyle{plain}
\bibliography{references}

@article{Burr1983,
  author  = {S. A. Burr},
  title   = {Diagonal {R}amsey numbers for small graphs},
  journal = {Journal of Graph Theory},
  volume  = {7},
  number  = {1},
  year    = {1983},
  pages   = {57--69},
  note    = {DOI: \href{https://doi.org/10.1002/jgt.3190070108}{10.1002/jgt.3190070108}}
}

@article{ChartrandZhang2026BICA,
  author  = {Gary Chartrand and Ping Zhang},
  title   = {Are there greater expectations for diagonal {R}amsey numbers?},
  journal = {Bulletin of the Institute of Combinatorics and its Applications},
  volume  = {107},
  year    = {2026},
  pages   = {26--31},
  note    = {\url{https://bica.the-ica.org/Volumes/107/Reprints/Problem_1-Reprint.pdf}}
}

@article{ChartrandZhang2026JCMCC,
  author  = {Gary Chartrand and Ping Zhang},
  title   = {Target {R}amsey numbers in graphs},
  journal = {Journal of Combinatorial Mathematics and Combinatorial Computing},
  volume  = {131},
  year    = {2026},
  pages   = {353--371},
  note    = {DOI: \href{https://doi.org/10.61091/jcmcc131-17}{10.61091/jcmcc131-17}}
}

@misc{Lecomte2026,
  author       = {Guillaume Lecomte},
  title        = {Connected Counterexamples for Target {R}amsey Numbers},
  year         = {2026},
  howpublished = {arXiv preprint \href{https://arxiv.org/abs/2608.06446}{arXiv:2608.06446v1} [math.CO]}
}

@article{LinLi2009,
  author  = {Qizhong Lin and Yusheng Li},
  title   = {On {R}amsey numbers of fans},
  journal = {Discrete Applied Mathematics},
  volume  = {157},
  number  = {1},
  year    = {2009},
  pages   = {191--194},
  note    = {DOI: \href{https://doi.org/10.1016/j.dam.2008.05.004}{10.1016/j.dam.2008.05.004}}
}

@article{MotaSarkozySchachtTaraz2015,
  author  = {Guilherme Oliveira Mota and G{\'a}bor N. S{\'a}rk{\"o}zy and Mathias Schacht and Anusch Taraz},
  title   = {Ramsey numbers for bipartite graphs with small bandwidth},
  journal = {European Journal of Combinatorics},
  volume  = {48},
  year    = {2015},
  pages   = {165--176},
  note    = {DOI: \href{https://doi.org/10.1016/j.ejc.2015.02.018}{10.1016/j.ejc.2015.02.018}; \href{https://arxiv.org/abs/1602.05972}{arXiv:1602.05972}}
}

@article{ErdosGallai1959,
  author  = {Paul Erd{\H{o}}s and Tibor Gallai},
  title   = {On maximal paths and circuits of graphs},
  journal = {Acta Mathematica Academiae Scientiarum Hungaricae},
  volume  = {10},
  year    = {1959},
  pages   = {337--356},
  note    = {DOI: \href{https://doi.org/10.1007/BF02024498}{10.1007/BF02024498}}
}

@article{McKay1998,
  author  = {Brendan D. McKay},
  title   = {Isomorph-free exhaustive generation},
  journal = {Journal of Algorithms},
  volume  = {26},
  number  = {2},
  year    = {1998},
  pages   = {306--324},
  note    = {DOI: \href{https://doi.org/10.1006/jagm.1997.0898}{10.1006/jagm.1997.0898}}
}

@article{McKayPiperno2014,
  author  = {Brendan D. McKay and Adolfo Piperno},
  title   = {Practical graph isomorphism, {II}},
  journal = {Journal of Symbolic Computation},
  volume  = {60},
  year    = {2014},
  pages   = {94--112},
  note    = {DOI: \href{https://doi.org/10.1016/j.jsc.2013.09.003}{10.1016/j.jsc.2013.09.003}}
}

@misc{TargetRamseyV3,
  author       = {{N. Yoshida (Crazykimwipe)}},
  title        = {Smallest counterexamples for target {R}amsey numbers: the bowtie and the square grid},
  year         = {2026},
  howpublished = {Zenodo, DOI: \href{https://doi.org/10.5281/zenodo.24687470}{10.5281/zenodo.24687470}},
  note         = {GitHub release \texttt{v3.0.0}: \url{https://github.com/Crazykimwipe/target-ramsey-counterexamples/releases/tag/v3.0.0}}
}

@misc{bkll,
 author={Balogh, József and Kostochka, Alexandr and Lavrov, Mikhail and Liu, Xujun},
 title={Monochromatic paths and cycles in 2-edge-colored graphs with large minimum degree},
 year={2021},
 howpublished={\href{https://arxiv.org/abs/1906.02854}{arXiv:1906.02854}}
}

@misc{bktw,
 author={B{\"o}ttcher, Julia and Kohayakawa, Yoshiharu and Taraz, Anusch and W{\"u}rfl, Andreas},
 title={An extension of the blow-up lemma to arrangeable graphs},
 year={2013},
 howpublished={\href{https://arxiv.org/abs/1305.2059}{arXiv:1305.2059}}
}

@misc{egj,
 author={Ehard, Stefan and Glock, Stefan and Joos, Felix},
 title={Pseudorandom hypergraph matchings},
 year={2019},
 howpublished={\href{https://arxiv.org/abs/1907.09946}{arXiv:1907.09946}}
}

@article{AllenBrightwellSkokan2013,
  author={P. Allen and G. Brightwell and J. Skokan},
  title={{Ramsey-goodness---and otherwise}},
  journal={arXiv:1010.5079},
  year={2010}
}

@article{BucicSudakov2023,
  author={Matija Buci\'c and Benny Sudakov},
  title={{Tight Ramsey bounds for multiple copies of a graph}},
  journal={Advances in Combinatorics},
  year={2023}
}

@article{BurrErdosSpencer1975,
  author={S. A. Burr and P. Erd\H{o}s and J. H. Spencer},
  title={{Ramsey theorems for multiple copies of graphs}},
  journal={Transactions of the American Mathematical Society},
  year={1975}
}

@article{ErdosSimonovits1983,
  author={P. Erd\H{o}s and M. Simonovits},
  title={{Supersaturated graphs and hypergraphs}},
  journal={Combinatorica},
  year={1983}
}

@article{OmidiRaeisiRahimi2017,
  author={G. R. Omidi and G. Raeisi and Z. Rahimi},
  title={{Stars versus stripes Ramsey numbers}},
  journal={arXiv:1701.04191},
  year={2017}
}

@article{Vizing1964,
  author={V. G. Vizing},
  title={{On an estimate of the chromatic class of a p-graph}},
  journal={Diskretnyi Analiz},
  year={1964}
}

@article{ChartrandZhangStrongSets,
  author={Gary Chartrand and Ping Zhang},
  title={Strong Ramsey Numbers of All Sets of Three Graphs of Size 3},
  journal={Axioms},
  volume={15},
  number={8},
  pages={611},
  year={2026},
  doi={10.3390/axioms15080611}
}

@article{BurrRoberts1974,
  author={S. A. Burr and J. W. Roberts},
  title={On Ramsey numbers for linear forests},
  journal={Discrete Mathematics},
  volume={8},
  pages={245--250},
  year={1974},
  doi={10.1016/0012-365X(74)90136-8}
}

\end{document}